\documentclass[11pt,a4paper]{article}
\usepackage[T1]{fontenc}
\usepackage[utf8]{inputenc}
\usepackage{amsmath,amsthm,amssymb,mathtools,mathpazo}
\usepackage[scaled=.90]{helvet}
\usepackage{courier}
\usepackage[a4paper,textwidth=445pt,textheight=685pt,top=75pt,headheight=23pt,headsep=14pt,footskip=30pt]{geometry}
\usepackage{microtype,xcolor,fancyhdr,titlesec,tikz,needspace,enumitem,booktabs}
\usepackage[font=small,labelfont=bf,labelsep=period]{caption}
\definecolor{ink}{HTML}{192C40}
\definecolor{sea}{HTML}{046664}
\definecolor{slate}{HTML}{44586C}
\definecolor{rust}{HTML}{994323}
\definecolor{tint}{HTML}{EEF6F5}
\usepackage[unicode,colorlinks,allcolors=sea,bookmarksnumbered=true,
 pdftitle={Rich unit circles and planar unit distances},pdfauthor={József Solymosi}]{hyperref}
\usepackage{bookmark}
\renewcommand{\headrule}{\hbox to\headwidth{\color{slate!45}\leaders\hrule height .35pt\hfill}}
\titleformat{\section}{\Large\bfseries\color{ink}}{\textcolor{sea}{\thesection}}{.65em}{}
\titleformat{\subsection}{\large\bfseries\color{ink}}{\textcolor{sea}{\thesubsection}}{.65em}{}
\titlespacing*{\section}{0pt}{2.0ex plus 1.6ex minus .3ex}{1.05ex}
\titlespacing*{\subsection}{0pt}{1.85ex plus 1ex minus .3ex}{.8ex}
\newtheoremstyle{main}{7pt plus 2pt}{7pt plus 2pt}{\normalfont}{}{\bfseries\color{ink}}{.}{.5em}{}
\theoremstyle{main}
\newtheorem{theorem}{Theorem}[section]
\newtheorem{lemma}[theorem]{Lemma}
\newtheorem{proposition}[theorem]{Proposition}
\newtheorem{corollary}[theorem]{Corollary}

\numberwithin{equation}{section}
\newcommand{\step}[1]{\par\smallskip\noindent\textbf{#1.}\enspace}
\newcommand{\doi}[2]{\href{https://doi.org/#1}{\emph{#2}}}
\setlist{leftmargin=1.8em,topsep=4pt,itemsep=4pt,parsep=1pt}
\newcommand{\E}{\mathbb E}
\newcommand{\Prob}{\mathbb P}
\newcommand{\R}{\mathbb R}
\newcommand{\C}{\mathbb C}
\newcommand{\ind}{\mathbf 1}
\newcommand{\cC}{\mathcal C}
\newcommand{\cR}{\mathcal R}
\newcommand{\cE}{\mathcal E}
\newcommand{\eps}{\varepsilon}
\newcommand{\dd}{\,\mathrm d}
\newcommand{\K}{\mathbb K}
\newcommand{\starc}{C_{\!*}}
\newcommand{\av}{\sum_v\alpha_v}
\newcommand{\needA}{\hyperref[eq:A]{\textup{(A)}}}

\newcommand{\qF}{\mathcal F}
\newcommand{\qBnd}{\mathcal B}
\begin{document}
\setlength{\abovedisplayskip}{7.5pt plus 2pt minus 2pt}
\setlength{\belowdisplayskip}{7.5pt plus 2pt minus 2pt}
\thispagestyle{plain}

\begin{center}
{\huge\bfseries\color{ink}Rich unit circles and planar unit distances\par}
\vspace{12pt}
{\large József Solymosi\par}
\vspace{5pt}
{\small Department of Mathematics, University of British Columbia, Vancouver, Canada\\
Óbuda University, Budapest, Hungary\par}
\vspace{3pt}
{\small{solymosi@math.ubc.ca}\par}
\end{center}
\begin{abstract}
For each $b>2$ we prove that among $N$ points in the plane the number of unit circles containing at least $k$ points is $O_b(N^2/k^b)$ throughout a range $2\le k\le N^{\delta_b}$, where $\delta_b>0$. We give an explicit range for $b=3.02$ and deduce an upper bound of $O(n^{4/3-c})$ for the number of unit distances, with $c=1/(3.375\cdot10^{149})$. The proof assigns a rotation to a pair of points on a circle. Too many rich circles would produce a table in which the rotations have large arithmetic height while their alternating quotients on rectangles have small height. Six chord equations rule out such a table. The proof follows the key ideas of the OpenAI proof (2026) improving the $4/3$ exponent in Erd\H{o}s's unit-distance problem.
\end{abstract}
\begin{quote}\small
\end{quote}

\section{Introduction}\label{sec:intro}
Two distinct points lie on at most two unit circles. How much do we gain if we ask each circle to contain many points? For a finite set $P_0\subset\C$, write
\[
 Q_k(P_0)=\bigl\{q\in\C:\#\{x\in P_0:|x-q|=1\}\ge k\bigr\},
 \qquad M_k(N)=\max_{|P_0|=N}|Q_k(P_0)|.
\]
The centre need not belong to $P_0$. Counting ordered pairs of distinct points gives $k(k-1)M_k(N)\le 2N(N-1)$. Our main result permits an arbitrarily large power of $k$ in the denominator, at the cost of restricting its range.

\begin{theorem}\label{thm:main}
For every real $b>2$ there exist positive constants $C_b,\delta_b$ such that
\[
 M_k(N)\le C_b\,N^2/k^b \qquad \text{for all integers }2\le k\le N^{\delta_b}.
\]
\end{theorem}

In particular, if $k\to\infty$ and $\log k=o(\log N)$, then $M_k(N)=o(N^2/k^A)$ for every fixed $A>0$. Simply take $b>\max\{A,2\}$. For fixed $k$, including $k=3$, the estimate is still quadratic in $N$. The question whether $M_3(N)=o(N^2)$ is Erd\H{o}s problem~104. Several solutions were announced in December 2026, see~\cite{E104}. A construction of Elekes~\cite{Elekes} gives $M_3(N)\gg N^{3/2}$.

\begin{theorem}\label{thm:numeric}
Let $t_*=5\cdot10^{48}$ and $\delta_*=(6t_*^3)^{-1}$. Then
\[
 M_k(N)\le 4t_*^{210}\,\frac{N^2}{k^{151/50}}
 \qquad(2\le k\le N^{\delta_*}).
\]
\end{theorem}

\begin{corollary}\label{cor:unit}
Let $U(n)$ be the maximum number of unordered pairs at distance one determined by $n$ points in the plane. Then
\[
 U(n)\ll n^{4/3-c},\qquad c=\frac{\delta_*}{450}=\frac{1}{3.375\cdot10^{149}}.
\]
\end{corollary}

Erd\H{o}s posed the unit-distance problem in 1946~\cite{Erdos} and conjectured that $U(n)=n^{1+o(1)}$. In May 2026 a construction found by an OpenAI model~\cite{OAIlower} disproved this conjecture. Alon et al.~\cite{Alon} give an account of the proof. Sawin~\cite{Sawin} showed that $U(n)>n^{1.014}$ for infinitely many $n$, and Chen and Wang~\cite{CW} announced larger exponents. In the other direction Spencer, Szemerédi and Trotter~\cite{SST} proved the bound $O(n^{4/3})$. Pach, Raz and the author~\cite{PRS} showed that a conjecture on rigid frameworks would improve this by a power of $\log n$. OpenAI~\cite{OAI} proved a power saving over $4/3$. Chen and Wang~\cite{CW} made the saving explicit. They bound the number of incidences of any $n$ points and $m$ unit circles, and for $m=n$ the saving in the exponent is $2^{-2^{664}}/514560000000$.

Here we obtain a larger explicit saving by allowing the centres to vary freely and studying circles of much lower richness. Section~\ref{sec:unit} explains why even a short range with an exponent greater than three suffices. It also gives a bound for $n$ points and $m$ unit circles, see Corollary~\ref{cor:inc}. The optimization to find the quantitative exponent was done solely by ChatGPT Astra 6.3. For the use of LLMs, check the AI declaration at the end of the paper. 

\paragraph{Formal verification and availability.}
The main results have been formally verified in Lean 4
using Mathlib. The complete source files, together with
instructions for reproducing the verification, are
available at
\url{https://doi.org/10.5281/zenodo.25745050}.

\medskip
Our starting point is the arithmetic method of OpenAI~\cite{OAI}. In particular, we use its strategy of selecting a dense incidence subgraph, specializing the two complex coordinates, studying the orders of reciprocal differences, and seeking an algebraic obstruction to cancellation. Two steps play a central role here. A four-edge walk gives one partition that works for all the coordinate tests. At the other end of the proof a finite table with six columns suffices for the algebraic contradiction. In our proof we managed to omit the entropy argument, the ultraproduct and the differentiation of the OpenAI proof and tried to simplify all steps. The proof is still complex, and it has many parts. We present the proof in separate short parts to make it easier to follow. 

\subsection{What a circle gives us}\label{sec:toy}
The usual incidence bound for curves gives $M_k(N)\ll N^2/k^3+N/k$ for unit circles. Indeed Székely's theorem~\cite[Theorem~8]{Szekely} bounds the incidences of $N$ points and $m$ such circles by $O((Nm)^{2/3}+N+m)$. Compare this with $km$ for sufficiently large $k$, and use pair counting for bounded $k$.

For lines the exponent three is sharp in the range of interest. Take the $N=km$ points of $\{1,\ldots,k\}\times\{1,\ldots,m\}$ with $m\ge4k$. Each line $y=ax+c$ with integer $1\le a\le m/(2k)$ and $1\le c\le m/2$ contains $k$ points. This gives $\gg N^2/k^3$ lines. Taking $m$ exponential in $k$ rules out the analogue of Theorem~\ref{thm:main} for lines when $b>3$.

What extra information comes with a pair on a unit circle? If $x$ and $y$ are on the circle about $q$, the complex number $\lambda_{xy}=(x-q)/(y-q)$ is the rotation taking the radius at $y$ to the radius at $x$. Put two points $x,x'$ in the rows of a table and two others $y,y'$ in the columns. When all four points lie on this circle, each radius occurs once above and once below the fraction bar in the alternating quotient. Hence
\[
 \frac{\lambda_{xy}\lambda_{x'y'}}{\lambda_{xy'}\lambda_{x'y}}=1.
\]
\begin{center}\begin{minipage}{\linewidth}\centering
\begin{tikzpicture}[x=1cm,y=1cm]
 \coordinate (O) at (0,0);
 \draw[slate,thick] (O) circle (1.58);
 \foreach \a/\s in {0/y,53.1301/y',159.3903/x,212.5204/x'} {
   \draw[slate!65] (0,0)--(\a:1.58);
   \node at (\a:1.94) {$\s$};}
 \foreach \a in {0,53.1301} \fill[rust] (\a:1.58) circle (2.9pt);
 \foreach \a in {159.3903,212.5204} \fill[sea] (\a:1.58) circle (2.9pt);
 \fill[ink] (O) circle (1.6pt) node[below] {$q$};
 \draw[rust,->,thick] (0:.72) arc (0:53.13:.72);
 \draw[sea,->,thick] (159.39:.72) arc (159.39:212.52:.72);
 \node at (5.85,.27) {\large $\begin{array}{c|cc}
        &\color{rust}y&\color{rust}y'\\ \hline
 \rule{0pt}{2.6ex}\color{sea}x & t^3 & t^2 \\[3pt]
 \color{sea}x'& t^4 & t^3
 \end{array}$};
 \node at (5.85,-1.28) {$\displaystyle \frac{t^3\,t^3}{t^2\,t^4}=1$};
\end{tikzpicture}

{\small\color{slate}Take $q=0$, $y=1$, $y'=t$, $x=t^3$ and $x'=t^4$. The drawing uses $t=(3+4i)/5$.}
\end{minipage}\end{center}

\step{The entries can be arithmetically large}
Put $\theta=(3+4i)/5$ and $t=\theta^n$. The usual absolute value of each rotation is one. How can we distinguish $t$ from $t^{100}$ by size? Think of the height of a reduced fraction $a/b$, which is $\log\max\{|a|,|b|\}$. For a ratio of Gaussian integers the same rule holds after cancelling common Gaussian factors, with complex modulus in place of absolute value.

Here $\theta=(2+i)/(2-i)$, with coprime numerator and denominator of norm five, so $h(\theta)=\tfrac12\log5$ by~\eqref{eq:height}. The four heights are $3,2,4,3$ times $nh(\theta)$. The quotient has height zero.

\step{Several circles}
Take a collection of circles and make a partial table indexed by points on both sides. Fill a position $(x,y)$ if some circle in the collection passes through both points. Choose one such circle to define $\lambda_{xy}$. The four entries of a rectangle may now use four different centres. The four ratios need no longer cancel exactly. Nevertheless, a counterexample will force the quotient to have small height compared with each entry. This is the arithmetic part of the proof.

The example shows why this alone cannot give a contradiction. We could even put arbitrarily many points on our one circle, and every rectangle would still cancel. What we must secure is a table whose row points escape every curve of a prescribed degree. That is where the number of circles through a typical point becomes decisive.

\Needspace{9\baselineskip}
\subsection{The route to the contradiction}\label{sec:route}
We start at the end of the argument. Suppose that many rows of the table are filled in the same six columns. Call the column points $y_1,\ldots,y_6$. Although the centre witnessing an entry may change from one position to the next, the chord determines a symmetric expression in the rotation and its inverse. Indeed,
\[
 \lambda_{xy_j}+\lambda_{xy_j}^{-1}
 =2-(x-y_j)(\bar x-\bar y_j).
\]
As a function of $x$, the right-hand side lies in the span of just $1,x,\bar x,x\bar x$. After this symmetrization the six columns therefore satisfy at least two independent linear relations. A two-by-two determinant converts these into a relation among the ratios $\lambda_{xy_j}/\lambda_{xy_l}$. Divide each ratio by the corresponding ratio in a fixed row. The result is precisely a rectangular quotient. The challenge is to recover one entry from these quotients. We will do this by showing that \emph{every} relation among the ratios has a symmetry forced by the chord equations.

Why should there be any cancellation when the centres vary? A useful model is the exact factorization $\lambda_{xy}=u_x/u_y$. It forces every rectangular quotient to equal one. We will obtain an approximate version of this factorization, separately for each absolute value of a number field. There will be a scale $S$ tending to infinity and numbers $U_{x,v}$ such that on the selected entries
\[
 -\log|\lambda_{xy}|_v=U_{x,v}-U_{y,v}+\text{error},
\]
where the weighted sum over $v$ of the absolute errors is small compared with $S$. The endpoint terms cancel around a rectangle. The individual heights will still be large. In fact every entry we keep will have height at least $S/4$.

Here is the logical order of the proof.
\begin{enumerate}
\item \textbf{An edge test.} In Sections~\ref{sec:graph}--\ref{sec:switch} we select the incidence graph and replace each radius by a pair of reciprocal numbers. At each scale we ask which of the two coordinates puts the endpoints of an edge in the same cell. We call the smaller fraction of the two answers the minority.
\item \textbf{From tests to rotations.} Assume provisionally that most of the integrated minority mass comes from scales where the minority fraction is tiny. This is the essential content of \needA\ in Section~\ref{sec:orders}. At these scales a disagreement can usually be charged to one endpoint. In Section~\ref{sec:masses} adding the charges with signs produces the $U_{x,v}$, while adding them without signs gives the lower bound for the height.
\item \textbf{Six common columns.} Sections~\ref{sec:rows} and~\ref{sec:chord} select rows escaping every curve of degree at most $256$. The chord equations then force one entry to have small height. This contradicts the lower bound.
\item \textbf{Why the minority is small.} Sections~\ref{sec:paths}--\ref{sec:growth} prove \needA\ independently. Resampling a point on a circle and resampling a circle through a point give two different laws on paths of length two. A suitable partition makes their average score a square up to a small error. A product formula bounds that same score from above.
\end{enumerate}

Readers interested primarily in the unit-distance exponent can go directly to Section~\ref{sec:unit}. It uses only the theorem statements. Appendix~\ref{app:quant} gives the constants for Theorem~\ref{thm:numeric} by estimating three specific tests in place of all possible tests.

\Needspace{13\baselineskip}
\section{Choosing the incidences}\label{sec:graph}
Suppose Theorem~\ref{thm:main} fails for a fixed $b>2$. For $n=1,2,\ldots$ use $C_b=n$ and $\delta_b=1/n$ to obtain a violation. Keep a finite family of $m$ distinct centres witnessing it, and choose exactly $k$ of the incidences at each centre. Thus
\[
 mk^b>nN^2,\qquad k^n\le N,\qquad mk(k-1)\le2N(N-1).
\]
The last inequality and the first force $k\to\infty$. We will use just
\begin{equation}\label{eq:regime}
 k\longrightarrow\infty,\qquad k=N^{o(1)},\qquad m\ge N^2/k^b .
\end{equation}
All limits refer to this sequence. Implicit constants may depend on $b$.

\step{What we need from the graph}
The two sides play different roles. We need many neighbours at a centre to avoid an algebraic curve. We need many more at a point, since we will restrict the available columns repeatedly. Average degrees alone allow large pieces of the graph to have no contact with each other. A label could then be constant along every edge and vary from piece to piece.

One maximization will give both degree bounds and control of the labels. A centre with a single edge contributes no pair of points. This is why we subtract one per centre in the numerator. The extra power $\gamma$ in the denominator will give a saving for small subsets.

\subsection{A maximizing rectangle}
We use a variant of the maximizing-rectangle argument of~\cite[Section~2]{OAI}.
Set $\gamma=1/(2(b-1))$, so $0<\gamma<1/2$. With $e(U,V)$ the edge count, choose $P,Q$ maximizing
\[
 \frac{e(U,V)-|V|}{(|U|/N+|V|/m)^{1+\gamma}}
\]
over $U\subseteq P_0$ and subsets $V$ of the $m$ centres with positive denominator. Put $E=E(P,Q)$, $t=|P|/N+|Q|/m$ and $L=|E|-|Q|$. Both sides are nonempty, since the full graph has positive numerator. Its denominator is $2^{1+\gamma}$, so $L/t^{1+\gamma}\ge m(k-1)/2^{1+\gamma}$. Comparing with the full graph and counting ordered point pairs gives
\[
 mkt^{1+\gamma}/8\le L\le
 \sqrt{|Q|\sum_{q\in Q}d(q)(d(q)-1)}\le N\sqrt{2m}\,t^{3/2}.
\]
Here $d$ denotes degree in the selected graph. We used Cauchy--Schwarz on the positive parts of $d(q)-1$, then $|Q|\le mt$ and $|P|\le Nt$. Hence $t^{1/2-\gamma}\gg k\sqrt m/N\ge k^{-(b-2)/2}$, so $t\gg k^{-(b-1)}$. We next turn this lower bound on $t$ into minimum degrees. Deleting a point $x$ and using maximality gives
\[
 L-d(x)\le L(1-1/(Nt))^{1+\gamma}.
\]
For a centre $q$ the loss in $L$ is $d(q)-1$ and the fraction removed is $1/(mt)$. Using $(1-s)^{1+\gamma}\le1-s$ we obtain the degree lower bounds
\begin{equation}\label{eq:degree}
 d_Q:=L/(mt)\gg kt^\gamma\gg\sqrt k,\quad
 d_P:=L/(Nt)=(m/N)d_Q\ge N/k^b
\end{equation}
eventually. Deleting a centre actually gives $d(q)\ge1+d_Q$.

In particular both lower bounds tend to infinity. We use only the selected graph from now on, with $P$ on the point side and $Q$ on the centre side.

\subsection{When does a label spread through the graph?}\label{sec:expansion}
Pick an edge $xq$ uniformly in $E$. Write $\omega$ for its law and $\mu,\kappa$ for the laws of $x,q$. Thus a vertex is sampled in proportion to its degree. Conditional on one endpoint, the other is a uniform neighbour.

Suppose both endpoints carry labels. If the labels usually agree, we would like to predict them both by one fixed label. We will also need to know that the two endpoints rarely miss this prediction \emph{together}. The following two bounds explain the difference.

\step{A small-set inequality}
Choose $U\subseteq P$ and $V\subseteq Q$. Write
\[
 B=\omega(U,V),\quad D=\mu(U)+\kappa(V),\quad
 s=\frac{|U|}{Nt}+\frac{|V|}{mt},\quad \theta=L/|E|.
\]
Here $D$ is the expected number of chosen endpoints, $B$ the probability of choosing both. Thus $D-B$ is the probability of choosing at least one and $D-2B$ that of choosing exactly one.

Maximality gives $B\le\theta s^{1+\gamma}+|V|/|E|$. Apply maximality again to $P\setminus U,Q\setminus V$. Their rectangle has mass
\[
 1-D+B\le\theta(1-s)^{1+\gamma}+|Q\setminus V|/|E|
 \le \theta(1-s)+1-\theta.
\]
Consequently $\theta s\le D-B$. Also $|V|/|E|\le\kappa(V)/d_Q\le D/d_Q$. Since $\theta\ge1-1/d_Q\ge1/2$ eventually,
\begin{equation}\label{eq:small}
 B\le (D-B)s^\gamma+D/d_Q\le \big((2D)^\gamma+1/d_Q\big)D.
\end{equation}
The power $\gamma$ is the reason for the exponent $1+\gamma$ in the maximization. For $D>0$ the ratio $B/D$ therefore tends to zero whenever $D\to0$. Thus two rare endpoint events have a further saving on their intersection.

\step{A cut and a labelling}
If $s\le1/2$, the first inequality gives $(1-2^{-\gamma}-2/d_Q)D\le(1+2^{-\gamma})(D-2B)$. Otherwise apply it to the complement. Thus for a fixed sufficiently large $\Lambda=\Lambda(b)$ we have eventually
\begin{equation}\label{eq:binary}
 \min(D,2-D)\le(\Lambda/2)(D-2B).
\end{equation}
For a labelling $\ell$ of the vertices, take $U$ and $V$ to be the vertices with a given label on the two sides and sum~\eqref{eq:binary} over the labels. Each disagreement counts twice. For a label $c$ of largest combined mass we get
\begin{equation}\label{eq:agree}
 \mu\{\ell\ne c\}+\kappa\{\ell\ne c\}\le\Lambda\Prob_\omega(\ell(x)\ne\ell(q)).
\end{equation}
Indeed the sum of the minima dominates the mass outside $c$, since every other class has mass at most one.

For later use, if the edge disagreement probability is $p$, the total mass missing $c$ is at most $\Lambda p$. Applying~\eqref{eq:small} to these two sets bounds the probability of two misses by $\Lambda p((2\Lambda p)^\gamma+1/d_Q)$. No independence of the endpoints is assumed.

\section{What remains of a circle after specialization?}\label{sec:grids}
We use the ideas of~\cite[Sections~2 and~4]{OAI} on specialization, heights and thresholds. A radius has complex modulus one, so measuring the radii only in the original plane cannot distinguish them by size. We need several absolute values at once. We therefore move the incidence equations to a number field.

Initially give each vertex $y$ the pair $(y,\bar y)$ of complex coordinates, using the actual point or centre. Thus every edge satisfies $(x-q)(\bar x-\bar q)=1$.

\step{Passing to a number field}
Form the $\mathbb Q$-subalgebra $A$ of $\C$ generated by $i$, the four lists
\[
 (x)_{x\in P},\quad(\bar x)_{x\in P},\quad(q)_{q\in Q},\quad(\bar q)_{q\in Q},
\]
and the inverses of all nonzero differences within each list. Take a maximal ideal $\mathfrak m$ of $A$. By Zariski's lemma~\cite[Theorem~10.34.1]{Stacks} the field $\K=A/\mathfrak m$, finitely generated as a $\mathbb Q$-algebra, is a finite extension of $\mathbb Q$.

For completeness, take a maximal algebraically independent subset $T$ of a finite set of algebra generators of $\K$. Clearing denominators in the monic equations of the other generators over $\mathbb Q(T)$ shows that $\K$ is integral over $\mathbb Q[T,1/g]$ for a single nonzero polynomial $g$. This ring must be a field, since a monic equation for the inverse of any nonzero element puts that inverse in the ring. If $t\in T$, then $t-c$ is a nonunit for any rational $c$ with $t-c\nmid g$. Hence $T$ is empty.

\step{The equations we retain}
Denote the images of the two coordinates by $z_y,w_y$. The inverted differences stay nonzero, so each coordinate is injective separately on $P$ and on $Q$. Moreover
\begin{equation}\label{eq:recip}
 d_{xq}:=z_x-z_q\ne0,\qquad w_x-w_q=d_{xq}^{-1}\qquad(xq\in E).
\end{equation}
We keep exactly the old edges, even if new pairs happen to satisfy the equation. Hence two points still have at most two common neighbours. At any embedding $\K\hookrightarrow\C$ we use the pairs $(z_y,w_y)\in\C^2$ as they stand. We need no identity $w_y=\overline{z_y}$ after specialization.

For example, for two edges $xq,yq$ put $\lambda=d_{xq}/d_{yq}$. Then
\[
 (z_x-z_y)(w_x-w_y)
 =(d_{xq}-d_{yq})(d_{xq}^{-1}-d_{yq}^{-1})
 =2-\lambda-\lambda^{-1}.
\]
This is the chord equation from the introduction in its new coordinates.

\subsection{The product formula and height}\label{sec:heights}
An absolute value indexed by a place $v$ will be written $|\cdot|_v$. Put $n_{\K}=[\K:\mathbb Q]$. At an infinite place use the complex modulus and weight $\alpha_v=2/n_{\K}$, since $\K$ contains a square root of $-1$. At a finite place $\mathfrak p$ use $|a|_v=(\mathrm N\mathfrak p)^{-\operatorname{ord}_{\mathfrak p}(a)}$ and weight $1/n_{\K}$. The infinite weights sum to one. We use $\log^+t=\max(0,\log t)$. For $a\in\K^\times$ the product formula~\cite[Theorem~7.15]{Milne} gives
\begin{equation}\label{eq:height}
 \av\log|a|_v=0,\qquad h(a):=\av\log^+|a|_v=\tfrac12\av\big|\log|a|_v\big|.
\end{equation}
Set $h(0)=0$. Then $h(a^{-1})=h(a)$ for $a\ne0$, $h(a^2)=2h(a)$ and $h(ab)\le h(a)+h(b)$. For a sum of $r\ge1$ terms the height is at most the sum of their heights plus $\log r$. Indeed, the local absolute value of a sum is bounded by the largest absolute value of a summand at a finite place and by $r$ times that maximum at an infinite place.

The last expression for $h$ in~\eqref{eq:height} is particularly useful. The positive and negative logarithms balance, so the height measures half the total variation in size over all places. It can be large even for a number of complex modulus one.

\subsection{Measuring a rotation by counting thresholds}\label{sec:orders}
If $a$ and $b$ are real numbers, the tests $s<a$ and $s<b$ give different answers on an interval of length $|a-b|$. Apply this at every place to the negative logarithms of two edge lengths. The resulting lengths of intervals measure twice the height of the rotation.

For the grid argument we need only a finite list of places. Keep the infinite places and those finite places where an edge difference $d_e$ or a nonzero $d_e-d_{e'}$ has modulus different from one. This list suffices for the products and quotients of the $d_e$ and for the path calculations below. At other places the corresponding logarithms are zero. When we use the height of a general field element, as in the proof of Proposition~\ref{prop:six}, we always sum over all places.

For a uniform edge $e$ write $a_{e,v}$ for its \emph{order} and $Y_e(s)$ for the result of a threshold test. More precisely, put
\[
 a_{e,v}=-\log|d_e|_v,\quad Y_e(s)=\ind_{\{s<a_{e,v}\}},\quad
 f_v(s)=\min\{\Prob_\omega(Y=1),\Prob_\omega(Y=0)\}.
\]
For example, if $xq$ and $yq$ are incident at $q$, then
\begin{equation}\label{eq:threshold}
 2h(d_{xq}/d_{yq})
 =\av |a_{xq,v}-a_{yq,v}|
 =\av\int_\R |Y_{xq}(s)-Y_{yq}(s)|\dd s .
\end{equation}
The subscript $v$ on a bit is implicit. We call $f_v(s)$ the minority fraction.

\step{The scale}
Let $m_v$ be the least level with $\Prob_\omega(a_{e,v}\le m_v)\ge1/2$. Then $f_v(s)=\E_\omega|Y_e(s)-\ind_{\{s<m_v\}}|$. Write $\int_{I,v}$ for integration in $s\in I$ including grid expectation when present, and $\int$ for $\sum_v\alpha_v\int_{\R,v}$. In particular
\[
 S=\int f=\av\E_\omega|a_{e,v}-m_v|,\qquad F=\int f^2 .
\]
In the last formula we compared each edge with the median by the same interval calculation.

\step{The minority estimate}
For the selected graphs and the reciprocal models just constructed, we will prove
\begin{equation*}\tag{A}\label{eq:A}
 \boxed{\displaystyle S\longrightarrow\infty,\qquad F=o(S).}
\end{equation*}
These two statements say different things. To see this, consider one list of orders, a fraction $p\le1/2$ equal to $L>0$ and all the others zero. Then $f=p$ on $[0,L)$ and zero elsewhere. Its contributions to $S,F$ at weight one are $pL,p^2L$. Taking $L=p^{-2}$ makes the first large and their ratio small as $p\to0$.

In general, give a place and level mass proportional to $\alpha_v f_v(s)\dd s$. The mean minority fraction under this law is $F/S$. Thus \needA\ says that most of the total minority mass occurs where the minority itself is rare. This is exactly the regime in which the intersection estimate in Section~\ref{sec:expansion} saves a factor.

We use \needA\ to reach the contradiction first. Its proof begins in Section~\ref{sec:paths}. The path calculation in Section~\ref{sec:pathfact} will serve both parts of the argument. In particular, it will hold uniformly in the choices of thresholds.

\section{Turning threshold bits into vertex labels}\label{sec:switch}
The bit $Y_{xq}$ belongs to an edge. To split it into contributions from $x$ and $q$ we need a test that can be performed at the two vertices separately. The reciprocal equation gives us two such tests.

\subsection{Two grids for a single edge}
At a finite place let two vertices share a row if $|\Delta z|_v\le e^{-s}$ and a column if $|\Delta w|_v\le e^s$. These are equivalence relations by the ultrametric inequality. By~\eqref{eq:recip}, outside threshold equalities an edge shares its row precisely for $s<a_{xq,v}$ and its column precisely for $s>a_{xq,v}$. Thus a bit tells us which label agrees. These grid rows and columns describe cells in the two coordinates. They are separate from the point indices of the rotation table.

\begin{center}\begin{minipage}{\linewidth}\centering
\begin{tikzpicture}[x=.9cm,y=.78cm,font=\small]
\foreach \x in {0,7.1}{
 \begin{scope}[shift={(\x,0)}]
 \draw[slate!35] (-1.5,-.5)--(1.5,-.5) (-1.5,.5)--(1.5,.5)
  (-.5,-1.5)--(-.5,1.5) (.5,-1.5)--(.5,1.5);
 \draw[slate!45] (-1.5,-1.5) rectangle (1.5,1.5);
 \end{scope}}
\fill[sea!14] (-1.48,-.48) rectangle (1.48,.48);
\fill[rust!14] (6.62,-1.48) rectangle (7.58,1.48);
\draw[sea,thick] (-1,0)--(1,0);
\draw[rust,thick] (7.1,-1)--(7.1,1);
\foreach \x/\y in {-1/0,7.1/-1}
 \fill[ink] (\x,\y) circle (2.7pt) node[above right] {$x$};
\foreach \x/\y in {1/0,7.1/1}
 \fill[ink] (\x-.075,\y-.085) rectangle (\x+.075,\y+.085) node[above right] {$q$};
\node[sea] at (0,-1.99) {Same row, $Y=1$};
\node[rust] at (7.1,-1.99) {Same column, $Y=0$};
\draw[slate,->] (2.15,0)--(4.95,0) node[midway,above] {increase $s$};
\end{tikzpicture}
\end{minipage}\end{center}
At an infinite place take independent square grids of meshes $4e^{-s},4e^s$ in the two complex planes, each rotated uniformly and translated uniformly modulo a cell. Use half-open cells and a common grid for all vertices in each coordinate. An edge is \emph{consistent} if it shares just its row for $Y=1$ and just its column for $Y=0$. Write $\iota$ for the fraction of inconsistent edges. At finite places $\iota=0$ almost everywhere. Two such grids and consistent edges are also used in~\cite[Section~4]{OAI}, where the grids are translated but not rotated.

\step{The role of the random rotation}
Rotation makes the distribution of the shift in the threshold the same for every direction. We shall use this to cancel its mean.
To compute the displacement, fix a pair of distinct vertices in the first coordinate. A pair at distance $e^{-u}$ has projected distances $Ae^{-u},Be^{-u}$, where $A,B$ are the absolute direction cosines in the rotated axes. Along each axis, the fraction of translations giving a collision is one minus the projected distance divided by the mesh, truncated at zero.

The row collision probability for distance $e^{-u}$ is $\Prob(s<u+X)$. The two fractions are $(1-Ae^{s-u}/4)_+,(1-Be^{s-u}/4)_+$. Take $U,V$ independent and uniform in $(0,1)$, also independent of the rotation. The event $U>Ae^{s-u}/4$, $V>Be^{s-u}/4$ has the desired conditional probability. Solving for $s$ gives the displacement
\[
 X=\log\frac{4}{\max(A/U,B/V)},\qquad
 X\le c:=\log(4\sqrt2),\qquad \Prob(X<-r)\le(\sqrt2/4)e^{-r}\quad(r\ge0).
\]
These bounds follow from $\max(A,B)\ge1/\sqrt2$ and $A+B\le\sqrt2$. A column collision for distance $e^d$ has probability $\Prob(s>d-X)$. For either test, relative to the ideal step, the integrated signed error is $\E X$, the absolute cost is $\E|X|=O(1)$, and the cost at distance at least $h_0\ge c$ from the step is $O(e^{-h_0})$. Indeed a displacement changes the indicator on an interval of length $|X|$, of which $(|X|-h_0)_+$ lies beyond distance $h_0$. Integrating the tail bound proves the last estimate. The auxiliary variables describe the marginal probability for one pair. All vertices use the same pair of grids. Their collision events can be dependent. Summing the two error bounds gives an integrated failure cost of $O(1)$ for each edge and hence $\int\iota=O(1)$ by averaging.

\subsection{What a path of length two tells us}\label{sec:pathfact}
Consider any path with distinct ends, with either a point or a centre in the middle. For a labelling let $R_1,R_2,R_o$ denote agreement on the two edges and on the outer pair. Write
\[
 D=R_o-\tfrac12(R_1+R_2)
   =\tfrac12(b_1+b_2)-b_o,
\]
where $b$ denotes disagreement. Thus $D$ compares the end-to-end disagreement with the average disagreement on the two edges. We need an upper bound on its integral.

\step{An exact cancellation}
Let $\Delta_1,\Delta_2$ be the two $z$-jumps from the middle. The $w$-jumps are their reciprocals by~\eqref{eq:recip}, in either orientation. Write
\[
 a=-\log|\Delta_1|_v,\quad b'=-\log|\Delta_2|_v,\quad u=-\log|\Delta_1-\Delta_2|_v,\quad d=\log|\Delta_1^{-1}-\Delta_2^{-1}|_v .
\]
Since $\Delta_1^{-1}-\Delta_2^{-1}=(\Delta_2-\Delta_1)/(\Delta_1\Delta_2)$, we have $u+d=a+b'=2m$, where $m$ is the midpoint of the two incident orders. It is unrelated to the median $m_v$. Let $D_z,D_w$ be the row and column scores. For the ideal tests, integration of differences of steps gives
\begin{equation}\label{eq:full}
 \int_{\R,v}D_z=u-m=m-d=\int_{\R,v}D_w .
\end{equation}
This remains exact for the grids since the signed errors cancel with coefficients $1,-1/2,-1/2$. Also $\sum_v\alpha_v(u-m)=0$ by~\eqref{eq:height}.

\step{Changing the coordinate once}
The full integrals are equal, but a single switch of coordinate can make the score smaller. We retain the size of this decrease, because it will bound how often the outer vertices agree in both coordinates.
Use rows for $s<t$ and columns for $s\ge t$, with score $D_t$. Set $G_v(t)=(\min(t-d,u-t))_+$. This nonnegative quantity measures the depth of the cut inside the interval where the outer pair passes both ideal tests. For example, at a finite place suppose $a=b'=0$ and $u>0$. Then $d=-u$. The outer pair agrees twice for $-u<s<u$. A cut at zero drops exactly $u$ from the full column integral, while a cut outside this interval drops nothing.

In general, integrating $D_z-D_w$ up to $t$ with the ideal tests gives
\[
 \min(t,u)+\min(t,d)-\min(t,a)-\min(t,b')
 =\big(|a-b'|/2-|t-m|\big)_+-\big(|u-m|-|t-m|\big)_+ .
\]
Here we used $\min(t,m+r)+\min(t,m-r)=2\min(t,m)-(r-|t-m|)_+$ for $r\ge0$. To see which term wins, suppose first that $a\le b'$. If $a=b'$ the first tent is zero. At a finite place with $a<b'$ the ultrametric inequality gives $u=a$. At infinity, when $b'-a\ge\log 2$, we have $|\Delta_1-\Delta_2|_v\ge |\Delta_1|_v/2$ and $u\le a+\log 2$. In the remaining case $m-a<(\log 2)/2$. By symmetry we have in all cases $\min(u,m)\le\min(a,b')+c_v$, where $c_v=\log2$ at infinity and zero otherwise. Thus $|a-b'|/2\le(m-u)_++c_v$. The change is at most $c_v$ if $u\le m$, and at most $c_v-G_v(t)$ otherwise. Restoring the grids costs at most $4\E|X|$ at infinity by the absolute error bound. Thus for every real $t$,
\begin{equation}\label{eq:tent}
 \boxed{\displaystyle\int_{\R,v}D_t+G_v(t)\le u-m+O(\ind_{\{v\mid\infty\}}).}
\end{equation}
Let $C_0$ dominate the absolute constant here. Summing over places and discarding $G_v$, for \emph{any} cuts $t_v$ we get
\begin{equation*}\tag{P}\label{eq:path}
 \boxed{\displaystyle\sum_v\alpha_v\int_{\R,v}D_{t_v}\le C_0.}
\end{equation*}
We first use this for the median cuts. When proving \needA\ we will need the term $G_v$ that we have just discarded.

\section{How a minority edge identifies an endpoint}\label{sec:masses}
The idea of predicting a rare event from its endpoints comes from the analysis of rare levels in~\cite[Sections~5--7]{OAI}. We explain how \needA\ gives the decomposition of Section~\ref{sec:route}. The small-set estimate~\eqref{eq:small} will do most of the work. If a label is shared by nearly all the vertices, an edge with different labels will usually have exactly one exceptional endpoint. We will count this edge at that endpoint.

Work first at a single grid. Choose the coordinate in which the majority of edges should agree, namely the row below the median and the column at or above it. Put $\zeta=\ind_{\{s<m_v\}}$. For any vertices $x,y$ write $b_{xy}$ for disagreement in this coordinate. On a consistent edge,
\[
 b_{xq}=|Y_{xq}-\zeta|.
\]
In particular the fraction of edge disagreements is at most $f+\iota$.

\step{Assigning a disagreement to a vertex}
Choose a label of largest combined mass in this coordinate. Let $I_y$ indicate that vertex $y$ misses it. Break ties by a fixed ordering of the vertices. The cell comparisons are measurable and there are only finitely many label patterns. There are three possibilities.
\[
\begin{array}{c|c|c}
 \text{endpoints missing the label} & I_x+I_q & b_{xq}\\\hline
 \text{neither}&0&0\\
 \text{one}&1&1\\
 \text{both}&2&0\ \text{or}\ 1
\end{array}
\]
Thus the only obstacle to adding the two miss indicators is the last line. By~\eqref{eq:agree},
\[
\ell:=\E_\mu I_x+\E_\kappa I_q\le\Lambda(f+\iota),\qquad j:=\E_\omega I_x I_q\le\ell .
\]
It is important to estimate $j$ before taking an average over grids. The power $1+\gamma$ in the small-set estimate would be in the wrong direction for a direct appeal to Jensen's inequality after averaging.

For $u>0$ put $\eta(u)=(2^\gamma+1)((2\Lambda u)^\gamma+1/d_Q)$. If $\ell\le2\Lambda u$, then~\eqref{eq:small} gives $j\le\eta(u)\ell$. In particular, by separating $\iota\le f$ from $\iota>f$,
\begin{equation}\label{eq:joint}
 f\le u\quad\Longrightarrow\quad j\le2\Lambda\eta(u) f+2\Lambda\iota .
\end{equation}

\step{From one level to the whole integral}
Only now do we invoke \needA. Define $C_{xq}=C_{qx}=\int I_xI_q$. The bound on $\ell$ implies that all miss integrals are finite, since every vertex has positive marginal mass. We want $\E_\omega C_{xq}=o(S)$.

For any $u>0$ we have, by~\eqref{eq:joint},
\[
 j\le 2\Lambda\eta(u)f+(2\Lambda/u)f^2+2\Lambda\iota.
\]
Indeed on $f>u$ use $j\le\ell\le\Lambda(f+\iota)$ and $f\le f^2/u$. For large graphs $S>0$ and hence $F>0$. Take $u=\sqrt{F/S}$. Then $\eta(u)\to0$ and $F/(uS)=u\to0$ by~\eqref{eq:A}. Consequently
\begin{equation}\label{eq:co}
 \E_\omega C_{xq}=\int j\le2\Lambda\eta(u)S+2\Lambda F/u+O(1)=o(S).
\end{equation}

The three terms account respectively for joint misses at rare levels, the minority mass on levels with $f>u$, and grid errors. Here we have used both limits in \needA. The second controls the middle term, and the first makes the bounded grid error negligible.

\subsection{Why each side contributes half}\label{sec:half}
An unsigned count will measure the size of an individual entry. A signed count will tell us how the four entries on a rectangle cancel. Define
\[
 H_y=\int I_y,\qquad U_{y,v}=\int_{\R,v}(1-2\zeta)I_y .
\]
Thus $H_y$ counts all misses, whereas $U_{y,v}$ counts those above the median positively and those below it negatively, at one place.

\step{One edge, with and without signs}
For any two vertices we have
\[
 0\le I_x+I_y-b_{xy}\le2I_xI_y .
\]
On a consistent edge $b_{xq}=|Y_{xq}-\zeta|$ and $(1-2\zeta)b_{xq}=Y_{xq}-\zeta$. The integrated failure probability is $O(1)$ for each edge. Integrating the two comparisons, with the absolute value taken after the local signed integration in the second, gives
\begin{align}
 \big|S-\E_\omega(H_x+H_q)\big|&\le 2\E_\omega C_{xq}+O(1),\label{eq:sum}\\
 \av|a_{xq,v}-m_v-U_{x,v}-U_{q,v}|&\le 2C_{xq}+O(1).\label{eq:signed}
\end{align}
The identity $\int_{\R,v}(Y_{xq}-\zeta)=a_{xq,v}-m_v$ explains the sign in~\eqref{eq:signed}. Thus the two uses of a miss are quite different. Its unsigned mass is a proxy for the size of the order, whereas its signed mass predicts the order itself relative to the median.

Equation~\eqref{eq:sum} determines the total for the two sides. We still need a lower bound on the share belonging to the centre. For this we return to a path $x$--$q$--$y$. Since $D=(b_{xq}+b_{yq})/2-b_{xy}$, the preceding comparison gives
\begin{equation}\label{eq:linear}
 D\ge I_q-\tfrac12(I_x+I_y)-I_xI_q-I_yI_q .
\end{equation}

\step{At most one exception}
For a path $x$--$q$--$y$ with distinct ends, take the cut $m_v$ at each place. By~\eqref{eq:path}, $\int D_{m_v}\le C_0$. The argument works with either side in the middle. Integrating~\eqref{eq:linear} gives
\[
 2H_q\le H_x+H_y+2C_{xq}+2C_{yq}+2C_0 .
\]
Summing two strict inequalities $H_q-H_x>2C_{xq}+C_0$ and $H_q-H_y>2C_{yq}+C_0$ would contradict this bound. Thus at most one neighbour $x$ has $H_q-H_x>2C_{xq}+C_0$. Bound the positive part by $H_q$ on that edge and use the same argument in reverse. With $A_P=\E_\mu H_x$ and $A_Q=\E_\kappa H_q$, we get
\[
 \E_\omega|H_x-H_q|\le4\E_\omega C_{xq}+2C_0+A_Q/d_Q+A_P/d_P=o(S)
\]
by~\eqref{eq:co} and~\eqref{eq:sum}.

\step{From neighbours to everyone}
We pass from the estimate along edges to the whole graph by testing all cuts by height. Take a median $M$ under the equal mixture of the endpoint laws and integrate~\eqref{eq:binary} for the cuts $\{H>t\}$. The smaller side is $\{H\le t\}$ below $M$ and $\{H>t\}$ above. Hence
\[
 \E_\mu|H_x-M|+\E_\kappa|H_q-M|\le(\Lambda/2)\E_\omega|H_x-H_q|=o(S).
\]
Since $A_P+A_Q=S+o(S)$, we have $M=S/2+o(S)$. In particular $\E_\omega(|H_q-S/2|+C_{xq})=o(S)$.

\subsection{Large rotations and small rectangle quotients}\label{sec:table}
For distinct $x,y$ on a common circle about $q$, put $\lambda=d_{xq}/d_{yq}$. By~\eqref{eq:threshold}, $2h(\lambda)=\int|Y_{xq}-Y_{yq}|$. It is conceivable that the two edges almost always have the same bit, even when both contribute many misses. The path inequality rules this out.

\step{A second use of the path score}
Pointwise, for the majority coordinate,
\[
 \max(b_{xq},b_{yq})\ge b_{xy}+I_q-I_xI_q-I_yI_q .
\]
Indeed, different outer labels force an incident disagreement. The extra term is positive only if $q$ alone misses the chosen label, in which case both incident edges disagree and the outer labels coincide. Using $2\max(a,b)=a+b+|a-b|$ and $2D=b_{xq}+b_{yq}-2b_{xy}$ gives
\[
 2I_q\le |b_{xq}-b_{yq}|+2I_xI_q+2I_yI_q+2D .
\]
If both edges are consistent, $|b_{xq}-b_{yq}|=|Y_{xq}-Y_{yq}|$. Integrate, using the failure bounds for the two edges and $\int D_{m_v}\le C_0$. This gives
\begin{equation}\label{eq:large}
 h(\lambda)\ge H_q-C_{xq}-C_{yq}-O(1).
\end{equation}

\step{Cancellation at the centre}
Subtract the two estimates underlying~\eqref{eq:signed} at each place. Both the median and the centre term cancel. Hence
\begin{equation}\label{eq:row}
 \av\big|-\log|\lambda|_v-U_{x,v}+U_{y,v}\big|\le2C_{xq}+2C_{yq}+O(1).
\end{equation}

\step{Keeping the good entries}
We test each edge before choosing the pairs. This makes the same endpoint term available each time a point occurs, even when two entries in the same row come from different circles.
Let $\starc=5\,000$ be the constant in Proposition~\ref{prop:six}. Fix $0<\eps\le1$ with $16\starc\eps\le1$. Keep an edge precisely when
\begin{equation}\label{eq:keep}
 |H_q-S/2|+C_{xq}\le\eps S/16 .
\end{equation}
By the last estimate of Section~\ref{sec:half} and Markov's inequality at least $3/4$ of the edges survive eventually. Take $S$ large enough that the bounded errors in~\eqref{eq:large} and~\eqref{eq:row} are at most $\eps S/16$. Two kept edges then give $h(\lambda)\ge S/4$ and error at most $\eps S$ in~\eqref{eq:row}.

Mark $(x,y)$ when $x\ne y$ and some centre $q$ has both edges $xq,yq$ kept. Choose one witness per marked position to define $\lambda_{xy}$. Even if four witnesses are different, the main terms in~\eqref{eq:row} add up to
\[
 (U_x-U_y)+(U_{x'}-U_{y'})-(U_x-U_{y'})-(U_{x'}-U_y)=0
\]
at each place, suppressing $v$. After summing over places the four errors total at most $4\eps S$. Height takes half the absolute logarithmic sum, so on every marked rectangle
\begin{equation}\label{eq:rect}
 \boxed{\displaystyle h(\lambda_{xy})\ge S/4,\qquad
 h\left(\frac{\lambda_{xy}\lambda_{x'y'}}{\lambda_{xy'}\lambda_{x'y}}\right)
 \le 2\eps S.}
\end{equation}

\section{Choosing six common columns}\label{sec:rows}

The algebraic obstruction in~\cite[Section~8]{OAI} uses a table of rotations whose rows satisfy a genericity condition. Here we give a finite version of the selection argument and specify exactly which polynomials the rows must detect.

Consider again the rotations in Section~\ref{sec:toy}. We can add as many rows as we like on one circle and still have exact cancellation in every rectangle. The obstruction is easy to describe in the specialized coordinates. All those rows satisfy the same quadratic equation
\[
 (z-u)(w-v)-1=0,
\]
where $(u,v)$ is the coordinate pair of the centre. We will choose rows that escape every algebraic curve up to a fixed degree. At the same time, we must keep six columns marked on \emph{all} the chosen rows. A centre witnesses an entry of the table and can vary from entry to entry. Both the row and the column indices are points of $P$.

Fix an embedding $\K\hookrightarrow\C$. We say that a set of rows \emph{detects degree $D$} if a polynomial in $\C[z,w]$ of total degree at most $D$ that vanishes at their pairs $(z_x,w_x)$ must be the zero polynomial. For instance, three noncollinear points detect degree one. In our application we will start with an expression of degree four and remove six square roots, doubling the degree at most six times. This accounts for the number $4\cdot 2^6=256$.

\begin{lemma}\label{lem:rows}
For all sufficiently large members of the sequence in~\eqref{eq:regime}, there are rows detecting degree $256$ and six distinct columns marked on every one of these rows.
\end{lemma}

The proof has two parts. We first fix a single column and find many marked rows outside any prescribed curve. We then use the dimension of a polynomial space to turn this statement about individual columns into a simultaneous one.

\step{A supply of columns}
Write $D=256$. By~\eqref{eq:degree} we may assume $d_Q\ge4112$ and $d_P\ge2048$. Call a centre eligible if it has at least $2D+2=514$ neighbours joined to it by kept edges, as defined in~\eqref{eq:keep}. A point $r$ is a candidate column if at least $d_P/4$ of its kept edges lead to eligible centres.

We claim that there are at least $d_P/8$ candidates. Of the $3|E|/4$ or more kept edges, at most $514|Q|\le |E|/8$ lead to ineligible centres. Among the others, at most $|P|d_P/4\le |E|/4$ come from points that fail the candidate test. At least $3|E|/8$ edges therefore remain.

To turn this edge count into a column count, fix $r\in P$. At each centre adjacent to $r$ in the selected graph, choose a second neighbour. The same second neighbour occurs at most twice, since two points determine at most two unit circles. Thus $d(r)\le2(|P|-1)$, and the number of candidates is at least
\[
 \frac{3|E|}{16|P|}\ge\frac{d_P}{8}.
\]

\step{Escaping one curve}
Fix a nonzero polynomial $g$ of total degree at most $D$, and write
\[
 g(z,w)=\sum_{j=0}^a g_j(z)w^j,\qquad g_a\ne0 .
\]
By~\eqref{eq:recip}, at a centre with coordinates $(u,v)$ the neighbours have $w=v+(z-u)^{-1}$. Clearing the denominator in the restriction of $g$ gives the polynomial
\[
 P_{u,v}(z)=\sum_{j=0}^a g_j(z)(z-u)^{a-j}\bigl(v(z-u)+1\bigr)^j.
\]
Its degree is at most $2D$. The useful evaluation is at the pole of the original substitution. All terms except the last vanish there, giving $P_{u,v}(u)=g_a(u)$. Since the first coordinates of the centres are distinct, at most $D$ centres have $g_a(u)=0$. At every other centre, at most $2D$ neighbours lie on $g=0$. Indeed their distinct first coordinates must be roots of the nonzero polynomial $P_{u,v}$.

Now fix a candidate $r$. At least $d_P/4-D$ of its eligible centres with kept edge to $r$ are outside the exceptional list. Each offers at least $514-512=2$ kept neighbours off the curve. We can therefore choose one of them, $x$, different from $r$. The position $(x,r)$ is marked. Again any one $x$ can occur at most twice. We have proved that for every candidate $r$ and every such $g$,
\begin{equation}\label{eq:anchor-spread}
 \#\{x:(x,r)\text{ is marked},\ g(z_x,w_x)\ne0\}
 \ge \tfrac12(d_P/4-D)\ge d_P/16.
\end{equation}

\subsection{Keeping the columns in common}\label{sec:select}

The order of the choices matters. If we fixed six columns now, the six large sets of rows in~\eqref{eq:anchor-spread} might have empty intersection. Instead we choose one row at a time, retaining a fraction of the columns at each step.

Let $A$ be the rows already chosen and $T$ the candidate columns still marked on all of $A$. For the space $\mathcal P_D$ of polynomials of total degree at most $D$, put
\[
 V(A)=\{g\in\mathcal P_D:g(z_x,w_x)=0\text{ for every }x\in A\}.
\]
Initially $A=\varnothing$, $V(A)=\mathcal P_D$ and $|T|\ge d_P/8$. While $V(A)\ne0$, take a nonzero $g\in V(A)$. Summing~\eqref{eq:anchor-spread} over $r\in T$ gives at least $|T|d_P/16$ marked positions outside $g=0$. Some row $x$ outside that curve consequently has at least $|T|d_P/(16|P|)$ marks in $T$. Replace
\[
 A\quad\text{by}\quad A'=A\cup\{x\},\qquad
 T\quad\text{by}\quad T'=\{r\in T:(x,r)\text{ is marked}\}.
\]
The rectangle $A'\times T'$ is fully marked. Since $g$ vanishes on $A$ and does not vanish at $x$, we have $V(A')\subsetneq V(A)$.

The dimension drops at each step, so there are at most
\[
 m_0=\dim\mathcal P_D=\binom{D+2}{2}=33\,153
\]
steps, by counting the monomials $z^i w^j$ with $i+j\le D$. By~\eqref{eq:degree} and $|P|\le N$ the fraction retained is at least
\[
 \frac{d_P}{16|P|}\ge\frac1{16k^b}\ge k^{-(b+1)}
\]
once $k\ge16$. Thus when $V(A)=0$ the number of columns left is at least
\[
 \frac{d_P}{8}\,k^{-(b+1)m_0}\ge\frac{N}{8k^{b+(b+1)m_0}}\ge6.
\]
The last inequality follows from $k=N^{o(1)}$ and the fact that $m_0$ is fixed. We now choose any six of the remaining columns. This proves Lemma~\ref{lem:rows}.\hfill$\square$

\step{The algebraic problem}
Write $p_i=(z_i,w_i)$ for the chosen row pairs. Call the six column pairs $(b_j,b'_j)$, $1\le j\le6$, the \emph{anchors}. The polynomial
\[
 D_j=(z-b_j)(w-b'_j)
\]
plays the role of a squared chord length. Set
\[
 L_j=2-D_j,\qquad F_j=L_j^2-4=D_j(D_j-4).
\]
The calculation in Section~\ref{sec:grids} eliminates the witnessing centre from each entry. It gives
\begin{equation}\label{eq:chord}
 \lambda_{ij}+\lambda_{ij}^{-1}=L_j(p_i).
\end{equation}
The following proposition is independent of the graph. We state it with an absolute constant that will suffice for the qualitative argument.

\begin{proposition}[Six anchors]\label{prop:six}
Suppose the rows detect degree $256$, the $b_j$ are distinct, and $\lambda_{ij}\in\K^\times$ satisfy~\eqref{eq:chord}. If every alternating rectangular quotient has height at most $H\ge0$, then
\[
 \min_{i,j} h(\lambda_{ij})\le \starc(1+H),\qquad \starc=5\,000.
\]
\end{proposition}

\section{Recovering one rotation from the chord equations}\label{sec:chord}

The obstacle in Proposition~\ref{prop:six} is that multiplying a whole row or a whole column by a nonzero scalar leaves every rectangular quotient unchanged. We need to see why the chord equations prevent these scalars from making every entry large.

Fix a reference row $i_0$. For each ordered pair of distinct anchors define
\[
 R_{i,jk}=\frac{\lambda_{ij}}{\lambda_{ik}},\qquad
 T_{i,jk}=\frac{R_{i,jk}}{R_{i_0,jk}}
 =\frac{\lambda_{ij}\lambda_{i_0k}}{\lambda_{ik}\lambda_{i_0j}}.
\]
Taking $R$ removes row scalars, and passing from $R$ to $T$ removes column scalars. Every entry of $T$ has height at most $H$, including the ones in row $i_0$, which equal $1$. As matrices with thirty columns, $R$ and $T$ differ only by nonzero column multipliers. The same subsets of their columns are linearly dependent.

We will find a relation among the columns of $T$ with coefficients of small height. When we move it back to $R$ we lose control of the coefficients, but gain a symmetry that allows us to recover the square of one rotation.

\step{Why six anchors suffice}
Each polynomial
\[
 L_j=2-b_jb'_j+b'_jz+b_jw-zw
\]
belongs to the four-dimensional space spanned by $1,z,w,zw$. There are therefore two linearly independent vectors $\xi,\psi\in\C^6$ with $\xi^{\mathsf T}L=\psi^{\mathsf T}L=0$, where $L=(L_j)_{j=1}^6$ is a column of polynomials. Write $\lambda_i$ for the column of the six entries in row $i$, and $\lambda_i^{-1}$ for the column of their inverses. The chord equations say that the two columns of
\[
 \begin{pmatrix}\xi^{\mathsf T}\\ \psi^{\mathsf T}\end{pmatrix}
 \begin{pmatrix}\lambda_i&\lambda_i^{-1}\end{pmatrix}
\]
sum to zero. Expanding its determinant gives
\[
 \sum_{j\ne k}(\xi_j\psi_k-\psi_j\xi_k)R_{i,jk}=0
 \qquad\text{for every }i.
\]
At least one coefficient is nonzero, by independence. This proves the required dependence.

The coefficient matrix just found is skew-symmetric and annihilates $L$. We need the same two properties for a relation yet to be chosen, possibly with quite different coefficients. This is the reason we took such care in selecting the rows.

\begin{lemma}\label{lem:all-ratio-relations}
Suppose the rows detect degree $256$, the $b_j$ are distinct and~\eqref{eq:chord} holds. Let $C=(c_{jk})$ be a complex matrix with zero diagonal. If $\sum_{j\ne k}c_{jk}R_{i,jk}=0$ for every row $i$, then
\begin{equation}\label{eq:skew}
 C^{\mathsf T}=-C,\qquad CL=0
\end{equation}
as identities over $\C[z,w]$.
\end{lemma}

On a single circle this conclusion can fail. For example, with the columns $1,t$ from Section~\ref{sec:toy}, one has $R_{i,12}=t$ for every row on that circle. The relation $R_{i,12}-t^2R_{i,21}=0$ fails skew symmetry for $t^2\ne1$, however many such rows we take.

\subsection{Why the six square roots are independent}\label{sec:finish}

The two solutions of $X+X^{-1}=L_j$ are $(L_j\pm\sqrt{F_j})/2$. A row gives us just one choice of the signs. The idea is to multiply the relation over all choices. We obtain an ordinary polynomial that vanishes on the selected rows, since one of its factors vanishes there. We must make sure that this operation cannot turn a nonzero algebraic expression into the zero polynomial. The last step of~\cite[Section~8]{OAI} also separates square roots, by a valuation that is odd on just one of the radicands, and changes their signs independently.

\begin{proof}[Proof of Lemma~\ref{lem:all-ratio-relations}]
Work first over the field $K_0=\C(z,w)$, with $z,w$ indeterminates. No nonempty product of distinct $F_j$ is a square in $K_0$. To see this, choose a factor $F_j$ in the product. The linear polynomial $z-b_j$ has multiplicity one in $F_j=D_j(D_j-4)$. It has multiplicity zero in every other $F_k$, because at $z=b_j$ the polynomial
\[
 F_k(b_j,w)=(b_j-b_k)(w-b'_k)
       \bigl((b_j-b_k)(w-b'_k)-4\bigr)
\]
is nonzero. The multiplicity in the product is odd, whereas every rational square has even multiplicity.

Adjoin roots $s_j^2=F_j$ one at a time. At each stage no nonempty product of the remaining $F_k$ is a square in the current field. Indeed, if such a product $P$ became a square upon adjoining $s_j$, we could write
\[
 P=(a+b s_j)^2=a^2+b^2F_j+2ab s_j
\]
with $a,b$ in the preceding field. Since $F_j$ was not a square there, $1,s_j$ are independent over that field and $ab=0$. Then either $P=a^2$ or $PF_j=(bF_j)^2$, both impossible by induction.

Thus the $2^6$ products $\prod_{j\in J}s_j$, $J\subseteq\{1,\ldots,6\}$, are a basis over $K_0$. Furthermore each independent change of signs is a field automorphism, since multiplication in this basis uses only the rules $s_j^2=F_j$.

\step{Removing the roots}
In this field consider
\[
 W(s)=\sum_{j\ne k}c_{jk}(L_j+s_j)(L_k-s_k).
\]
At $p_i$ take $s_j=\lambda_{ij}-\lambda_{ij}^{-1}$. Then $s_j^2=F_j(p_i)$ by~\eqref{eq:chord}, and $W(s)=4\sum_{j\ne k}c_{jk}R_{i,jk}=0$. Form the product
\[
 \mathcal N(z,w)=\prod_{\epsilon\in\{-1,1\}^6}
 W(\epsilon_1s_1,\ldots,\epsilon_6s_6).
\]
Before substituting $s_j^2=F_j$, this product is even in each $s_j$. The substitution therefore gives a polynomial in $z,w$. Give $z,w$ weight one and each $s_j$ weight two. Every factor has weight at most four, and the substitution preserves the degree bound since $\deg F_j=4$. Hence $\deg\mathcal N\le4\cdot2^6=256$.

At each row the product vanishes, even if some $F_j(p_i)=0$. Detection gives $\mathcal N=0$ identically. In the field generated by the six roots, at least one factor must vanish. Reversing the corresponding signs gives $W(s)=0$.

\step{Reading off the symmetry}
The coefficient of $s_js_k$ for $j\ne k$ in the basis above is $-(c_{jk}+c_{kj})$. It vanishes, proving skew symmetry. The coefficient of $s_j$ is then
\[
 \sum_{k\ne j}(c_{jk}-c_{kj})L_k=2\sum_k c_{jk}L_k.
\]
This coefficient also vanishes, giving $CL=0$.
\end{proof}

\subsection{A relation of controlled height}\label{sec:elim}

\noindent\emph{Proof of Proposition~\ref{prop:six}.}
We return to the normalized matrix $T$. Its entries have small height, but a relation among its columns can have arbitrarily large coefficients, if only because of a common multiplier. We fix this freedom by taking determinants.

Choose a minimally dependent set of $m\le30$ columns of $T$. Since no column is zero, $m\ge2$. The resulting submatrix has rank $m-1$. Choose $m-1$ independent rows of it and take the signed maximal minors of the resulting $(m-1)\times m$ matrix. These minors give coefficients $d_{jk}\in\K$, indexed by the chosen columns. Extend them by zero off the chosen set. Appending any row of the submatrix and expanding its zero determinant along that row gives
\[
 \sum_{j\ne k} d_{jk}T_{i,jk}=0\qquad\text{for all }i.
\]
At least one minor is nonzero by the rank, and every chosen column has nonzero coefficient by minimality.

\step{The height of a minor}
For a square matrix $M$ of order $r$ over $\K$, the local triangle inequalities give
\[
 h(\det M)\le \log(r!)+\sum_{a,b=1}^r h(M_{ab}).
\]
Indeed, at a place $v$ each determinant term has modulus at most $\prod_{a,b}\max(1,|M_{ab}|_v)$. The sum costs an additional factor $r!$ at infinite places only, and their weights sum to one. Here $r=m-1\le29$, so
\begin{equation}\label{eq:anchor-minors}
 h(d_{jk})\le \log(29!)+29^2H.
\end{equation}

Set $c_{jj}=0$ and $c_{jk}=d_{jk}/R_{i_0,jk}$ for $j\ne k$. We can now write each summand in two ways. We have
\begin{equation}\label{eq:anchor-twice}
 d_{jk}T_{i,jk}=c_{jk}\frac{\lambda_{ij}}{\lambda_{ik}}.
\end{equation}
The left side has controlled height. The right side exhibits a relation on $R$, so the matrix $C=(c_{jk})$ satisfies~\eqref{eq:skew}. No height bound on $R_{i_0,jk}$ is needed.

\subsection{Isolating an entry and obtaining the contradiction}\label{sec:end}

Choose $j$ with $c_{jk}\ne0$ for some $k$. Since $c_{kj}=-c_{jk}$, the terms with first index $j$ form a nonempty proper part of the minimal relation. Their sum cannot vanish on every row, for this would give a relation on fewer columns of $T$. Fix a row $i$ on which this sum is nonzero, and put
\[
 A=\sum_{k\ne j}d_{jk}T_{i,jk}\ne0,\qquad
 B'=\sum_{k\ne j}d_{kj}T_{i,kj}.
\]
These are the two sums in which $\lambda_{ij}$ occurs, once as a numerator and once as a denominator. By~\eqref{eq:anchor-twice} and skew symmetry,
\[
 A=\lambda_{ij}\sum_k c_{jk}\lambda_{ik}^{-1},\qquad
 B'=-\lambda_{ij}^{-1}\sum_k c_{jk}\lambda_{ik}.
\]
The identity $CL=0$ and the chord equations give
\[
 \sum_k c_{jk}\lambda_{ik}^{-1}=-\sum_k c_{jk}\lambda_{ik}.
\]
Thus $A$ and $B'$ have the same nonzero factor after removing the respective powers of $\lambda_{ij}$. In particular $B'\ne0$, and
\begin{equation}\label{eq:anchor-square}
 \boxed{\displaystyle \lambda_{ij}^2=\frac{A}{B'}.}
\end{equation}

We now use the normalized expressions for $A$ and $B'$. Each is a sum of at most five terms. By~\eqref{eq:height} and~\eqref{eq:anchor-minors},
\[
 \begin{aligned}
 h(\lambda_{ij})
 &\le \tfrac12\bigl(h(A)+h(B')\bigr)\\
 &\le \log5+5\bigl(\log(29!)+(29^2+1)H\bigr)
 \le \starc(1+H).
 \end{aligned}
\]
This proves Proposition~\ref{prop:six}.\hfill$\square$

\step{Back to the incidence graph}
Apply the proposition to the rows and six common columns of Lemma~\ref{lem:rows}. The first coordinates of the six anchors are distinct by Section~\ref{sec:grids}. Every position has a kept witness, so~\eqref{eq:rect} gives $H=2\eps S$ and also a lower bound on every entry. Since $16\starc\eps\le1$, we obtain, as soon as $S>8\starc$,
\[
 S/4\le \min_{i,j} h(\lambda_{ij})\le\starc(1+2\eps S)
 \le\starc+S/8<S/4 .
\]

This contradiction uses both parts of \needA. The estimate $F=o(S)$ allowed us to assign disagreements to endpoints with small total error. The growth $S\to\infty$ absorbed the bounded errors of the complex grids and the additive constant in the six-anchor proposition.

It remains to prove \needA. For this we return to the graph of Section~\ref{sec:graph}, the reciprocal coordinates of Section~\ref{sec:grids} and the path comparison of Section~\ref{sec:switch}. The next step is to choose a distribution of paths for which we can bound the mean score from below.

\Needspace{16\baselineskip}
\section{Detecting the minority on a two-edge path}\label{sec:paths}

We now prove \needA. Recall from Section~\ref{sec:orders} that $f=f_v(s)$
is the smaller of the two bit frequencies at place $v$ and level $s$.
We want to show that $S=\int f$ tends to infinity while
$F=\int f^2$ is small compared with $S$. We use the graph estimates and
the reciprocal coordinates, together with the pointwise inequalities
\eqref{eq:joint} and \eqref{eq:linear}. The proofs of both inequalities
are independent of \needA.

Fix a grid and consider a two-edge path. Suppose first that both edges
are consistent. If their bits differ, one edge follows a row and the
other a column. The path turns, and its endpoints disagree in both
coordinates. If the bits coincide, the endpoints agree in at least one
coordinate. They can agree in both, even when the endpoints are distinct.

\begin{center}\begin{minipage}{\linewidth}\centering
\begin{tikzpicture}[x=1cm,y=.84cm,thick,font=\small]
\foreach \x in {0,4.5,9}{
  \begin{scope}[shift={(\x,0)}]
  \draw[slate!35,thin] (-1.5,-.5)--(1.5,-.5) (-1.5,.5)--(1.5,.5)
  (-.5,-1.5)--(-.5,1.5) (.5,-1.5)--(.5,1.5);
  \draw[slate!45,thin] (-1.5,-1.5) rectangle (1.5,1.5);
  \fill[rust] (-.09,-.105) rectangle (.09,.105);
  \end{scope}}
\draw[sea,very thick] (-1,0)--(-.1,0);
\draw[rust,very thick] (0,.12)--(0,1);
\draw[sea,very thick] (3.5,0)--(4.4,0) (4.6,0)--(5.5,0);
\draw[sea,very thick] (9.1,.045)--(10,.18) (9.1,-.045)--(10,-.18);
\foreach \x/\y in {-1/0,0/1,3.5/0,5.5/0,10/.18,10/-.18}
 \fill[sea] (\x,\y) circle (2.7pt);
\node at (0,-1.98) {Opposite bits};
\node at (4.5,-1.98) {One shared label};
\node at (9,-1.98) {Both labels shared};
\end{tikzpicture}

{\small\color{slate}The square marks the middle vertex. Each dot is an outer vertex.}
\end{minipage}\end{center}

The three pictures give the values $-1,0,1$, respectively, for the sum
$D_z+D_w$ of the two scores from Section~\ref{sec:pathfact}. Thus a lower
bound on the average score limits the frequency of turns, provided we
can control double agreements. This is where the gain $G_v(t)$ in
\eqref{eq:tent} will enter. An outer pair that agrees in both coordinates
over a long interval gives a large gain at a suitable cut inside that
interval.

\step{Two ways of continuing an edge}
Fix a partition $\Pi$ of $Q$. For each edge $xq$ let $G=G(x,q)$ consist
of all edges $xq'$ at $x$ with $q'$ in the class $\Pi(q)$. We also use
$G$ for the corresponding set of centres. Start both experiments with a
uniform edge $xq$.

\begin{center}\begin{minipage}{\linewidth}\centering
\begin{tikzpicture}[x=1cm,y=1cm,thick]
 \draw[sea] (-1.6,0)--(0,.62)--(1.6,0);
 \draw[sea] (5,0)--(6.6,.62)--(8.2,0);
 \foreach \x/\y in {-1.6/0,1.6/0,6.6/.62}
    \fill[sea] (\x,\y) circle (2.6pt);
 \foreach \x/\y in {0/.62,5/0,8.2/0}
    \fill[rust] (\x-.09,\y-.09) rectangle (\x+.09,\y+.09);
 \node[above] at (0,.72) {$q$}; \node[above] at (6.6,.72) {$x$};
 \node[below] at (-1.6,-.06) {$x$}; \node[below] at (1.6,-.06) {$p$};
 \node[below] at (5,-.06) {$q$}; \node[below] at (8.2,-.06) {$q'$};
 \node[font=\small,color=slate] at (0,-.91) {Resample a point at $q$};
 \node[font=\small,color=slate] at (6.6,-.91) {Resample a centre in $G$};
\end{tikzpicture}
\end{minipage}\end{center}

In the first experiment, choose a point $p$ uniformly among the neighbours
of $q$. In the second, choose a centre $q'$ uniformly in $G$. In
particular $p=x$ and $q'=q$ are allowed. Given $q$ in the first
experiment, or $G$ in the second, the two edges are independent uniform
draws from the indicated set. Each edge separately has law $\omega$.
This resampling within a class is related to the conditional-copy argument of Katz and Tardos~\cite{KT}. Paths of length two with the middle vertex on either side, a bound for their scores by the product formula, and the cancellation of the linear terms when the two sides are added are also used in~\cite[Section~5]{OAI}. Here we will compare the two experiments by expanding a square.

Write $\Prob_i,\E_i$ for probability and expectation in experiment $i$,
and $\Prob_*,\E_*$ for the equal mixture. Let $D_i$ be the probability
of opposite bits, and $Z_i$ that of agreement of the endpoints in both
coordinates. Write $D_{\rm opp}=(D_1+D_2)/2$ and $Z=(Z_1+Z_2)/2$.

Why introduce the second experiment? Two independent draws from a
distribution $(p_j)$ agree with probability $\sum_j p_j^2$. The two
experiments will supply the two squared norms in the expansion of
$\|M-N\|_2^2$. By choosing $\Pi$ carefully, we will be able to use the
agreement on an edge for the cross term.

\subsection{From local predictions to a global minority}\label{sec:one}

Few turns in the first experiment mean that most centres can predict
the bit on their own edges. What prevents half the centres from always
predicting zero and the other half from always predicting one? We show
that such a division would force many double agreements.

\begin{lemma}\label{lem:mark}
At every grid, $f\ll D_1+Z_1+\iota$, where $\iota$ is the fraction of
inconsistent edges.
\end{lemma}

\begin{proof}
At each centre predict the more frequent bit, resolving ties arbitrarily.
If the local minority has frequency $r\le 1/2$, the prediction error is
$r$, whereas opposite bits occur with probability $2r(1-r)\ge r$. The overall
error is therefore at most $D_1$. Interchange the names of the bits and
their coordinates if necessary so that the centres predicting one have
$\kappa$-mass $y\le1/2$. Then $f\le\Prob_\omega(Y=1)\le y+D_1$.

Call an edge good if it is consistent and correctly predicted. All
other edges together have mass at most $e=D_1+\iota$. We can assume
$e<1/4$, since $f\le1/2$.

\step{Find one large label class}
In the coordinate corresponding to bit zero, let $U_j$ consist of the
points with label $j$, and $V_j$ of the centres with label $j$ predicting
zero. Put $s_j=\mu(U_j)+\kappa(V_j)$. Good edges at centres predicting
zero agree in this coordinate. Hence
\[
 \tfrac14\le1-y-e\le\sum_j\omega(U_j,V_j),
 \qquad \sum_j s_j\le2 .
\]
Take $\Lambda$ in Section~\ref{sec:expansion} large enough that
$(2/\Lambda)^\gamma\le1/32$. For $d_Q\ge32$, \eqref{eq:small} gives
$\omega(U_j,V_j)\le s_j/16$ whenever $s_j<1/\Lambda$.
If all classes were this small, they would account for at most $2/16$
of the edges. Choose a class with $s_j\ge1/\Lambda$ and mark precisely
$U_j$ and $V_j$. The unmarked mass is at least $y$.

\step{Count edges crossing the marks}
At a centre predicting zero, every good edge has the same mark at both
ends. At a centre $q$ predicting one, let $t_q$ be the fraction of its
neighbours that are marked and joined to $q$ by good edges. Put $t_q=0$
at all other centres. Any two such neighbours have the fixed label $j$
in the first coordinate and the label of $q$ in the second. Thus
\[
 \E_\kappa t_q^2\le Z_1,\qquad
 \E_\kappa t_q\le\sqrt{y Z_1}.
\]
Here we used the two independent draws at $q$, followed by
Cauchy--Schwarz on the set of centres predicting one.

The crossing probability is at most $e+\E_\kappa t_q$. The cut inequality
\eqref{eq:binary} now gives
\[
 y/\Lambda\le\min(1/\Lambda,y)
 \le(\Lambda/2)(e+\sqrt{y Z_1}).
\]
Using $\sqrt{y Z_1}\le y/\Lambda^2+\Lambda^2 Z_1/4$ and moving the
term in $y$ to the left gives $y\ll e+Z_1$. This proves the lemma.
\end{proof}

Since $D_1\le2D_{\rm opp}$ and $Z_1\le2Z$, we have proved
\[
 f\ll D_{\rm opp}+Z+\iota.
\]
The next step is to bound $D_{\rm opp}$ by $Z$ and small errors. We
will then multiply this inequality by $f$ and integrate. The factor
$f$ serves two purposes. It gives $f^2$ on the left, and it makes a
uniform error $\delta$ cost only $\delta S$, however long the intervals
of relevant thresholds may be. The grid failures contribute $O(1)$, so
we will also need $S\to\infty$.

\section{A single partition from a four-edge walk}\label{sec:walk}

For $g:P\to[-1,1]$ let $m_g(q)=\E[g(X)\mid q]$ be its average over
the point neighbours of $q$. We would like to replace $m_g(q)$ by the
average of $m_g$ on the class of $q$, for every choice of $g$. Singleton
classes give exact agreement, but then the second experiment always
repeats its edge. We need to control the number of classes.

\begin{lemma}\label{lem:walk}
Put $K=\max(1,2|E|/(d_P^2d_Q))$. If $0<\delta<1/2$ and
$1/d_Q\le\delta^4/4$, there is a partition $\Pi$ of $Q$ into at most
$2^{8\delta^{-8}\log(K+1)}$ classes such that
\begin{equation}\label{eq:partition}
 \sup_{g:P\to[-1,1]}
 \E_\kappa\big|m_g-\E_\kappa[m_g\mid\Pi]\big|\le2\delta .
\end{equation}
\end{lemma}

\begin{proof}
Each time a test fails, we refine the partition by a single bit. The
endpoints of a four-edge walk will be positively correlated for every
one of these bits. The bound on the number of common neighbours of two
points limits how many such correlations can coexist.

\step{A failed test gives a split}
Start with the one-class partition $\Pi_0$. If \eqref{eq:partition}
fails for $\Pi_{i-1}$, choose a witness $g_i$, and write
\[
 m_i=m_{g_i},\qquad \bar m_i=\E_\kappa[m_i\mid\Pi_{i-1}],\qquad
 B_i=\{q:m_i(q)>\bar m_i(q)\}.
\]
Split every class by membership in $B_i$ to obtain $\Pi_i$. Centre the
new bit within each old class by setting
\[
 r_i=\ind_{B_i}-\E_\kappa[\ind_{B_i}\mid\Pi_{i-1}].
\]
Then $|r_i|\le1$, its conditional mean on each old class is zero, and
\begin{align*}
 \E_\omega[g_i(X)r_i(q)]
 &=\E_\kappa[(m_i-\bar m_i)\ind_{B_i}]\\
 &=\tfrac12\E_\kappa|m_i-\bar m_i|>\delta .
\end{align*}
The second equality holds because the residual has mean zero.

\step{The same split is visible at both ends of a walk}
Draw $q\sim\kappa$, choose independent uniform neighbours $X,Y$ of
$q$, then choose independent uniform neighbours $Q_0,Q_1$ of $X,Y$,
respectively. This gives the walk
\[
 Q_0\ \text{---}\ X\ \text{---}\ q\ \text{---}\ Y\ \text{---}\ Q_1 .
\]
Each of its four edges has law $\omega$. Put
$h_i(X)=\E[r_i(Q_0)\mid X]$. Then
$\E_\mu g_i h_i>\delta$, so Cauchy--Schwarz gives
$\E_\mu h_i^2>\delta^2$. Applying it again, now with $|r_i|\le1$,
and using conditional independence of the two branches, we find
\begin{align*}
 \E[r_i(Q_0)r_i(Q_1)]
 &=\E_\kappa\big(\E[h_i(X)\mid q]\big)^2\\
 &\ge\big(\E_\omega[r_i(q)h_i(X)]\big)^2
   =(\E_\mu h_i^2)^2>\delta^4 .
\end{align*}

\step{Comparison with two independent centres}
For $x\ne y$, at most two centres are adjacent to both $x$ and $y$.
Hence
\[
 \Prob(X=x,Y=y)=\frac1{|E|}\sum_{q\sim x,y}\frac1{d(q)}
 \le\frac2{|E|d_Q}\le K\mu(x)\mu(y).
\]
The last inequality uses $\mu(x),\mu(y)\ge d_P/|E|$.
Passing independently from each point to a uniform neighbouring centre
takes $\mu\otimes\mu$ to $\kappa\otimes\kappa$. It follows that the
contribution to the endpoint law from $X\ne Y$, with its original
mass, is bounded by $K\kappa\otimes\kappa$.

On $X=Y$, an event of probability
$\rho_0=\E_\kappa[1/d(q)]\le1/d_Q$, replace the two endpoints by
independent draws from $\kappa$. The new endpoint law $\nu$ satisfies
\[
 \nu\le(K+\rho_0)\kappa\otimes\kappa,\qquad
 \E_\nu[r_i(Q_0)r_i(Q_1)]\ge\delta^4-\rho_0 .
\]
Indeed the replacement contributes zero correlation, and the deleted
part contributes at most $\rho_0$. We use this same law $\nu$ at every
stage of the refinement.

\step{Adding the correlations}
Put $\lambda=\delta^4/4$. After $t$ splits consider
\[
 H_t(a,b)=\prod_{i=1}^t(1+\lambda r_i(a)r_i(b)).
\]
Its mean under $\kappa\otimes\kappa$ is one. To see this, condition on
the $\Pi_{t-1}$-classes of the two independent centres. All earlier
factors are determined by these classes. The last factor has conditional
mean one by the centring of $r_t$. Removing the factors in reverse order
proves the assertion.

The product is positive. Taking logarithms lets us add the correlations
under $\nu$. By $\log(1+x)\ge x-x^2$ for $|x|\le1/2$, followed by Jensen's
inequality and our domination bound,
\[
 \frac{t\delta^8}{8}
 \le t\big(\lambda(\delta^4-\rho_0)-\lambda^2\big)
 \le\E_\nu\log H_t
 \le\log\E_\nu H_t\le\log(K+1).
\]
Thus the process must stop after at most $8\delta^{-8}\log(K+1)$
splits. Each split at most doubles the number of classes. At termination
there is no failing test, as required.
\end{proof}

\subsection{The two path distributions give a square}\label{sec:square}

We first choose the accuracy. Our graph has $|E|\le mk$ and
$d_P=(m/N)d_Q$ with $d_Q\to\infty$. By \eqref{eq:regime},
\[
 \frac{2|E|}{d_P^2d_Q}\le\frac{2kN^2}{md_Q^3}\le2k^{b+1}
\]
eventually. Thus $K+1\le k^{b+3}$ for large $k$. For each fixed
$\delta$ the bound on the number of classes is a fixed power of $k$,
whereas $d_P\ge N/k^b$ grows faster than every fixed power of $k$.
We may therefore take $\delta\downarrow0$ sufficiently slowly that
Lemma~\ref{lem:walk} applies and the number $J$ of classes satisfies
\begin{equation}\label{eq:accuracy}
 \rho:=1/d_Q+J/d_P\le\delta,\qquad \delta\le1/64 .
\end{equation}
For instance, use $\delta=1/(64j)$ on successive blocks of the sequence,
starting each block late enough for both requirements. Fix this partition
for each graph.

For any labelling of both vertex sets by a common alphabet, let $M_q$ be
the probability vector of the point labels at $q$, and $N_G$ the
probability vector of the centre labels in $G$. In the experiments of
Section~\ref{sec:paths}, the two probabilities of an outer agreement are
$\E_\kappa\|M_q\|_2^2$ and $\E_\omega\|N_G\|_2^2$. We now supply the
cross term.

\begin{lemma}\label{lem:square}
For the partition just chosen and every labelling, the score $D$ of that
labelling satisfies
\begin{equation}\label{eq:square}
 \left|\E_*D-\tfrac12\E_\omega\|M_q-N_G\|_2^2\right|\le4\delta .
\end{equation}
\end{lemma}

\begin{proof}
Give each label $c$ an independent fair sign $\eps_c$. Use the same sign
on both sides, so that the expectation of a sign product is the indicator
of equal labels. First keep the signs fixed. Write $g(x),b(q)$ for the
signs at a point and a centre, and put
\[
 m=\E[g\mid q],\qquad n=\E[b\mid G],\qquad
 \bar m=\E_\kappa[m\mid\Pi].
\]
Let $D^\pm$ be the score obtained by replacing the three agreement
indicators in $D$ with sign products. Writing all expectations on the
right with respect to $\omega$, we get
\[
 2\E_*D^\pm
 =\E m^2+\E n^2-2\E gb
 =\E(m-n)^2+2\E[(m-\bar m)(n-b)] .
\]
Indeed $\E gb=\E mb$, and $\E\bar m(n-b)=0$ because the group
$G(x,q)$ determines the class of $q$. The last term is bounded in
absolute value by $4\E|m-\bar m|\le8\delta$. Finally
\[
 \E_{\rm signs}(m-n)^2
 =\E_{\rm signs}\Big(\sum_c\eps_c(M_q(c)-N_G(c))\Big)^2
 =\|M_q-N_G\|_2^2 .
\]
Averaging over signs and dividing by two proves the claim.
\end{proof}

The order of choices matters. The partition was fixed before we took a
place, a level, a grid or an assignment of signs. Each of these choices
produces a test $g$ covered by the supremum in \eqref{eq:partition}.
Consequently the error in \eqref{eq:square} is uniform, regardless of
the number of labels.

\step{Counting turns}
Write $r_o,c_o$ for the outer row and column agreement indicators.
If both edges are consistent, then
\[
 r_o+c_o-1=\ind_{\{\text{both labels agree}\}}
            -\ind_{\{\text{opposite bits}\}} .
\]
In general the left side equals the double-agreement indicator minus
the no-agreement indicator. The displayed identity thus has error at
most one, supported on paths with an inconsistent edge, of probability
at most $2\iota$. On the other hand each consistent edge contributes
one agreement to the two tests together. Applying \eqref{eq:square}
to rows and columns separately gives
\[
 1-\iota-8\delta\le\E_*(r_o+c_o)
 \le1+Z-D_{\rm opp}+2\iota .
\]
We conclude that $D_{\rm opp}\le Z+3\iota+8\delta$. By
Lemma~\ref{lem:mark} this yields the pointwise bound
\begin{equation}\label{eq:fpoint}
 f\ll Z+\iota+\delta .
\end{equation}
Thus our only remaining probabilistic term is the chance that the
endpoints agree in \emph{both} coordinates.

\section{Comparing the two estimates for a path}\label{sec:cuts}

We have bounded the mean score from below by a square. The arithmetic
estimate \eqref{eq:tent} bounds its integral from above, with a further
saving when the outer pair can agree twice. We want to compare these
bounds at a cut of our choice. Two points need attention. The logarithm
of an outer difference is undefined on a repeat, and a constant error
per level has infinite integral over the whole real line.

\step{Repeats}
Write $\mathsf D$ for the event that the endpoints are distinct. For
any nonnegative function $H$ of the middle vertex,
\begin{equation}\label{eq:rep}
 \E_1[\ind_{\{x=p\}}H_q]\le d_Q^{-1}\E_\kappa H_q,\qquad
 \E_2[\ind_{\{q=q'\}}H_x]\le (J/d_P)\E_\mu H_x .
\end{equation}
In the first experiment the conditional repeat probability is $1/d(q)$.
In the second, given $x$, each nonempty group at $x$ contributes
$(|G|/d(x))(1/|G|)=1/d(x)$. This accounts even for singleton groups.
We will restrict the expectations to $\mathsf D$ with their original
weights throughout.

\step{A window for the uniform error}
Set $\tau=\sqrt{2\delta}$ and $h_0=\log(1/\tau)\ge\log(4\sqrt2)$.
For each place $v$ write $P_v(s)=\Prob_\omega(a_{e,v}\le s)$.
Let $l_v$ be the first level at which $P_v\ge\tau$ and $r_v$ the first
at which $P_v>1-\tau$. The set of edge orders is finite, so both
levels exist. Since $f_v=\min(P_v,1-P_v)$,
\[
 \{s:f_v(s)\ge\tau\}=[l_v,r_v),\qquad
 l_v\le m_v\le r_v,\qquad
 \Prob_\omega(a_{e,v}\notin[l_v,r_v])\le2\tau .
\]
The strict inequality in the definition of $r_v$ accounts for atoms.
The first interval is empty if $l_v=r_v$.

At infinite places extend the interval by $h_0$ in each direction.
At finite places leave the interval unchanged. Write
$\cC_v=[L_v,R_v]$ for the resulting window and
$\cR_v=\R\setminus\cC_v$ for its tails. Subscripts $\cC,\cR$ on an
integral restrict each place accordingly. We have
\begin{equation}\label{eq:windows}
 T:=\int_{\cC}1\le S/\tau+2h_0,\qquad
 f<\tau\ \text{on }\cR,\qquad \int_{\cR}\iota\ll\tau .
\end{equation}
Indeed, $\tau(r_v-l_v)\le\int_{\R,v}f$, and the infinite weights
sum to one. At an infinite place, an order in $[l_v,r_v]$ incurs
expected failure cost $O(e^{-h_0})$ outside the padded interval by
Section~\ref{sec:switch}. The remaining orders have probability at
most $2\tau$ and cost $O(1)$ each. Finite places contribute zero
to the failure integral.

\step{An integrable error in the tails}
For a cut $t\in\cC_v$, the coordinate selected outside $\cC_v$ is always
the majority coordinate. Indeed $m_v$ lies in the window, and the cut
chooses rows to the left and columns to the right. We can therefore
use the miss indicators $I_y$ of Section~\ref{sec:masses}.

On a path $y$--$x$--$y'$, with either type of vertex in the middle,
\eqref{eq:linear} says
\[
 D\ge I_x-\tfrac12(I_y+I_{y'})-I_xI_y-I_xI_{y'}.
\]
To recall why, the disagreement for a pair $a,b$ lies between
$I_a+I_b-2I_aI_b$ and $I_a+I_b$. Use the lower bound on the two
edges and the upper bound on the outer pair.

In the equal mixture, the middle vertex and a uniformly selected
endpoint have the same distribution, with half the mass on each side.
Thus the linear terms cancel in the full expectation, and each product
has mean $j$. On repeats the right side is at most $I_x$.
By \eqref{eq:rep}, removing the repeats from this lower bound costs
at most $\rho\ell$, where $\ell=\E_\mu I_x+\E_\kappa I_q$. Hence
\[
 \E_*[\ind_{\mathsf D}D]\ge-2j-\rho\ell .
\]
This error is integrable. Moreover, \eqref{eq:joint} gives an extra
small factor on the part of the error proportional to $f$.

\subsection{One bound for all choices of the cuts}\label{sec:uniform}

Choose a cut $t_v\in\cC_v$ at each place. At that place use rows for
$s<t_v$ and columns for $s\ge t_v$, with the same choice for every
path. Let
\[
 \cE_{v,t_v}=\int_{\cC_v,v}\E_\omega\|M_q-N_G\|_2^2,\qquad
 \cE_t=\av\cE_{v,t_v},
\]
where the probabilities refer to the selected coordinate.
The grid expectations are included in the integrals as in
Section~\ref{sec:orders}.

Inside the window, Lemma~\ref{lem:square} costs $4\delta$ per level.
Deleting repeats costs at most $\rho$ more since $D\le1$. Adding the
tail estimate just proved gives
\begin{align}
 \tfrac12\cE_{v,t_v}
 &\le\E_*\!\left[\ind_{\mathsf D}\int_{\R,v}D_{t_v}\right]
       +\mathcal L_v,\label{eq:lower}\\
 \mathcal L_v
 &:=(4\delta+\rho)|\cC_v|+\int_{\cR_v,v}(2j+\rho\ell).\notag
\end{align}
The integral inside the expectation is taken only for distinct
endpoints, with value zero assigned on repeats. For a distinct path the ideal score vanishes outside a bounded
interval. The integrated absolute error of each agreement test is
finite by Section~\ref{sec:switch}, so the integral is well defined.

The loss $\mathcal L_v$ is independent of the cut. On $\cR_v$ we have
$\ell\le\Lambda(f+\iota)$ and $f<\tau$, so \eqref{eq:joint} applies with
$u=\tau$. Summing the errors in \eqref{eq:lower} and using
\eqref{eq:windows} gives
\begin{align*}
 \mathcal L:=\av\mathcal L_v
 &\ll(\delta+\rho)(S/\tau+2h_0)+(\eta(\tau)+\rho)S+\tau\\
 &=o(S+1).
\end{align*}
In fact $\rho\le\delta=\tau^2/2$, $\tau^2h_0\to0$ and
$\eta(\tau)\to0$. This estimate requires no lower bound on $S$.

\step{Recovering the gain}
For each distinct path use the notation of Section~\ref{sec:pathfact}.
In particular $m$ is the midpoint of its two incident orders and
$u$ is the order of the outer difference. Set
\[
 A_v=\E_*[\ind_{\mathsf D}(u-m)]
\]
and let the gain $G_v(t)$ be zero on repeats. Combining \eqref{eq:lower}
and \eqref{eq:tent} gives
\begin{equation}\label{eq:master}
 \tfrac12\cE_{v,t}+\E_*G_v(t)\le
 B_v:=A_v+C_0\ind_{\{v\mid\infty\}}+\mathcal L_v
 \qquad(t\in\cC_v).
\end{equation}
In particular $B_v\ge0$. The same paths with the same probabilities
occur at every place. We can thus apply the product formula to each
path before averaging and obtain $\sum_v\alpha_v A_v=0$. For every
choice of cuts in the windows we conclude that
\[
 \tfrac12\cE_t+\av\E_*G_v(t_v)\le\av B_v=C_0+\mathcal L .
\]

For the last step of the proof we will need the local assertion
$\E_*G_v(s)\le B_v$ at \emph{every} $s\in\cC_v$. By \eqref{eq:master}
the same $B_v$ works at all these levels. We are free to set the cut
equal to the level being studied and then integrate against $f_v(s)$.
The bound controls an average over paths at each level. It requires no
choice of individual paths that work at all levels.

It remains to show that $C_0$ is negligible compared with $S$.
To do this we first obtain an estimate for the discrepancy alone in
which this constant disappears.

\section{Why the scale must grow}\label{sec:growth}

Suppose along a subsequence that $S\le M$ for some fixed $M>0$.
We will obtain one group of centres for which, on a fine grid in
each coordinate, the neighbours of a typical centre have almost the
same cell frequencies as the group itself. All centres in the group
are adjacent to a \emph{single} point. This simple fact will give an
obstruction to the two agreements. The bounded case is also excluded
separately in~\cite[Section~4]{OAI}, by a different argument.

\step{Removing the constant}
The constant in \eqref{eq:tent} arises when we switch grids. With one
coordinate throughout the line, the errors cancel exactly by
\eqref{eq:full}. Taking the cut at one endpoint of the window keeps
one coordinate throughout the window, leaving a switch only in a tail.

For the cut $L_v$, compare with the full column score. The difference
is the integral of $D_z-D_w$ to the left of $L_v$. At finite places it
is nonpositive by \eqref{eq:full} and \eqref{eq:tent}. At an infinite
place write $r_i,c_i$ for the incident row and column agreement
indicators. Bounding the difference of the two outer indicators by
one gives
\[
 D_z-D_w\le\tfrac12\sum_{i=1}^2(1-r_i+c_i).
\]
If both orders lie in $[l_v,r_v]$, each is at least $h_0$ above the
cut. The expected integral of the right side on this tail is therefore
$O(e^{-h_0})=O(\tau)$. The exceptional paths have probability at most
$4\tau$, and \eqref{eq:tent} bounds their excess over the full column
integral by $C_0$ per path. At $R_v$ the same argument interchanges
the coordinates and compares with the full row integral.

Thus at either endpoint the first term on the right of \eqref{eq:lower}
is at most $A_v+O(\tau)\ind_{\{v\mid\infty\}}$. The two endpoint cuts
use opposite coordinates throughout the window, apart from a null set.
Add their inequalities and sum over places. The $A_v$ cancel, leaving
\begin{equation}\label{eq:both}
 \mathcal E:=\int_{\cC}\E_\omega
 \big(\|M_q^z-N_G^z\|_2^2+\|M_q^w-N_G^w\|_2^2\big)
 \ll\mathcal L+\tau=o(S+1).
\end{equation}
Under our assumption $S\le M$ we therefore have $\mathcal E=o(1)$.

\step{Choosing two fine grids}
At an infinite place put $t=m_v+8M$. Multiply $z$ by $e^t$ and $w$
by $e^{-t}$. This preserves the reciprocal equation. We will see that
the shift $8M$ places most centres of a suitable group in a bounded
annulus about the common point.

For rows take $s\in t+\log800+[0,1]$, and for columns take
$s\in t-\log800-[0,1]$. Both bands lie in $\cC_v$ as soon as
$h_0>8M+\log800+1$. In the new units the row mesh $4e^{t-s}$ and
the column mesh $4e^{s-t}$, each on its own band, belong to
$[1/(200e),1/200]$. Thus each cell has diameter at most $1/100$,
and each fixed bounded disk meets a bounded number of cells.

At each infinite place select one grid in each band minimizing the
corresponding edge-averaged squared discrepancy. Such choices exist
because the graph admits only finitely many label patterns. Each band
has length one, so the sum of these two minima is bounded by the local
integral in \eqref{eq:both}. The two levels need not coincide. We are
comparing the two marginal distributions separately.

\step{Choosing a place and a group}
Sample an infinite place with its weight $\alpha_v$ and independently
a group $G$ with probability $|G|/|E|$. For the selected grids let
$e_q^2=\|M_q^z-N_G^z\|_2^2+\|M_q^w-N_G^w\|_2^2$ for $q$ in the group.
Then
\[
 \E_{v,G}\frac1{|G|}\sum_{xq\in G}|a_{xq,v}-m_v|\le S,
 \qquad
 \E_{v,G}\frac1{|G|}\sum_{xq\in G}e_q^2\le\mathcal E .
\]
The first inequality follows by discarding the finite places in the
definition of $S$. With probability at least $1/2$ the first group
average is at most $2M$. Conditional on this event, the mean of the
second group average is at most $2\mathcal E$. We can therefore fix
a place and a group satisfying both bounds.

\subsection{Two incompatible demands on one cell}\label{sec:geometry}

Translate the common point $x$ of the group to zero in both scaled
planes, carrying the grids along. Each centre now has coordinates
$(c,1/c)$. Let $\nu$ be the law of a uniform centre in the group,
and let $P_c$ be the distribution of a uniform point neighbour $(z,w)$
of that centre. We have
\begin{equation}\label{eq:hyper}
 (z-c)(w-1/c)=1,\qquad
 \nu\{1\le |c|\le e^{16M}\}\ge3/4 .
\end{equation}
Indeed $\log|c|=m_v+8M-a_{xq,v}$, and the bound $2M$ on the mean
deviation gives $|a_{xq,v}-m_v|\le8M$ for at least three quarters of
the centres.

Write $e_c$ for $e_q$ at this centre. By our choice of group,
$\E_\nu e_c\le(\E_\nu e_c^2)^{1/2}=o(1)$. Each individual cell
probability differs by at most $e_c$ between $P_c$ and $\nu$ in the
corresponding coordinate. For any union of $J_0$ cells this difference
is at most $J_0e_c$. We apply this comparison only to bounded families
of cells.

Let $\mathcal A$ be the union of the row cells meeting
$1\le|z|\le e^{16M}$, and $\mathcal B,\mathcal W$ the unions of column
cells meeting $|w|\le1$ and $|w|\le6$, respectively. Each union
contains $O_M(1)$ cells. By \eqref{eq:hyper} the first two have centre
mass at least $3/4$ in their respective coordinates.

\step{Almost all centres have bounded second coordinate}
Suppose $1/c\notin\mathcal W$, so $|1/c|>6$.
A neighbour with $z\in\mathcal A$ and $w\in\mathcal B$ would satisfy
$|z|\ge1/2$ and $|w|\le2$, hence $|z-c|>1/4$ and
$|w-1/c|>4$. This contradicts \eqref{eq:hyper}. Thus the two
events are disjoint under $P_c$. Comparing their probabilities with
the centre masses yields
\[
 1\ge P_c\{z\in\mathcal A\}+P_c\{w\in\mathcal B\}
 \ge 3/2-O_M(e_c).
\]
Every such centre incurs an error bounded away from zero in terms of
$M$. It follows that $\beta:=\nu\{1/c\notin\mathcal W\}=o(1)$.

\step{No row cell can carry positive limiting mass}
Now suppose $1/c\in\mathcal W$. A neighbour in the row cell of $c$
cannot have its second coordinate in $\mathcal W$. Otherwise
$|z-c|\le1/100$ and $|w-1/c|\le14$, again contradicting
\eqref{eq:hyper}.

Fix a row cell $J_1$ of centre mass $p=\nu\{c\in J_1\}$. For every
centre with $c\in J_1$ and $1/c\in\mathcal W$ we have
\[
 1\ge P_c\{z\in J_1\}+P_c\{w\in\mathcal W\}
 \ge p+1-\beta-O_M(e_c).
\]
Thus $p\le\beta+O_M(e_c)$ at those centres. Multiply by the indicator
of $c\in J_1$ and average, using $p\le1$ on the exceptional set.
We obtain
\[
 p^2=\E_\nu[p\,\ind_{\{c\in J_1\}}]
 \le2\beta+O_M(\E_\nu e_c)=o(1)
\]
uniformly in $J_1$. But the $O_M(1)$ row cells in $\mathcal A$ carry
total mass at least $3/4$. This contradiction proves $S\to\infty$.

\subsection{From double agreements to the minority integral}\label{sec:minority}

We can now absorb the constant in the uniform bound of
Section~\ref{sec:uniform}. In particular
\[
 \av B_v=C_0+\mathcal L=o(S).
\]
We will convert this estimate into $\int_{\cC}fZ=o(S)$.
On a path with distinct endpoints, double agreement requires
$d-h_v\le s\le u+h_v$, where $h_v=\log(4\sqrt2)$ at infinity
and zero elsewhere. This follows from the cell diameters at infinity
and from the definitions of the two equivalence relations at a finite
place. Inside this interval the gain $G_v(s)=(\min(s-d,u-s))_+$
can be small near either endpoint. We cut off two strips there.

\begin{center}\begin{minipage}{\linewidth}\centering
\begin{tikzpicture}[x=1cm,y=.56cm,font=\small]
 \fill[rust!15] (-.6,0) rectangle (1.45,1.45);
 \fill[rust!15] (6.55,0) rectangle (8.6,1.45);
 \fill[sea!11] (1.45,1.45)--(4,4)--(6.55,1.45)--cycle;
 \draw[slate,->] (-1.25,0)--(9.25,0) node[right] {$s$};
 \draw[sea,very thick] (-.6,0)--(0,0)--(4,4)--(8,0)--(8.6,0);
 \draw[rust,dashed] (-.6,0)--(-.6,1.45)--(8.6,1.45)--(8.6,0);
 \foreach \x/\l in {-.6/{d-h_v},1.45/{d+r},6.55/{u-r},8.6/{u+h_v}}{
  \draw[slate] (\x,.12)--(\x,-.12) node[below] {$\l$};}
 \node[sea] at (4,2.3) {$G_v(s)\ge r$};
 \node[rust] at (.12,1.98) {strip}; \node[rust] at (7.88,1.98) {strip};
 \draw[rust,<->] (-1,0)--(-1,1.45) node[midway,left] {$r$};
\end{tikzpicture}
\end{minipage}\end{center}

The two strips are $[d-h_v,d+r]$ and $[u-r,u+h_v]$.
The figure shows $u-d>2r$. If the strips cover the interval there is
no middle region. For fixed $\xi>0$ write $S_v=\int_{\R,v}f$ and take
$r=\xi S_v$ for \emph{every} path at $v$. There is nothing to prove
when $S_v=0$.

For each distinct path the two strips have total length at most
$2(r+h_v)$. As $f\le1/2$, their contribution is at most $r+h_v$,
even if they overlap. Away from the strips a double agreement requires
$G_v(s)\ge r$. At every $s\in\cC_v$ we can use \eqref{eq:master} at
$t=s$ to get $\Prob_*(G_v(s)\ge r)\le B_v/r$. Repeats have probability
at most $\rho$ by \eqref{eq:rep}. Altogether,
\[
 \int_{\cC_v,v}fZ\le\rho S_v+r+h_v+\frac{B_v}{r}S_v .
\]
The last term is $B_v/\xi$. This cancellation is the reason for using
one width proportional to $S_v$ at each place. No factor depending on
the number of places enters the sum. We get
\[
 \frac1S\int_{\cC} fZ\le
 \rho+\xi+\frac{\log(4\sqrt2)+\xi^{-1}\sum_v\alpha_v B_v}{S}.
\]
Passing to the limit along the sequence and then letting $\xi\downarrow0$ proves
\begin{equation}\label{eq:double}
 \int_{\cC} fZ=o(S).
\end{equation}

Finally multiply \eqref{eq:fpoint} by $f$ inside the windows and
use $f<\tau$ outside. We find
\[
 F=\int f^2\ll
 \int_{\cC} fZ+\int f\iota+\delta S+\tau S=o(S),
\]
since $\int f\iota=O(1)$ and $S\to\infty$. This completes the proof
of \needA. The contradiction of Section~\ref{sec:end} now applies
to any sequence of counterexamples. The bound follows
for every finite family of rich centres, and hence for the entire
set of centres. \hfill$\square$

\section{From rich circles to unit distances}\label{sec:unit}

Draw a unit circle about each of the $n$ points of a set $P_0$. Every unordered pair at distance one contributes exactly two incidences. If the degrees were all about $n^{1/3}$, we could be far outside the range of Theorem~\ref{thm:numeric}. The idea is to cut the plane so that the relevant richness is the number of points on a circle \emph{inside one part}.

\begin{proposition}\label{prop:transfer}
Suppose $3<B\le6$, $0<\delta<1/B$ and $M_r(s)\le Cs^2/r^B$ whenever $2\le r\le s^\delta$. Then
\[
 U(n)\ll_{B,C,\delta} n^{4/3-(B-3)\delta/9}.
\]
\end{proposition}

In particular, Theorem~\ref{thm:main} with $b=4$ gives a power saving after decreasing $\delta_4$ if necessary. To get the stated numerical saving we will use Theorem~\ref{thm:numeric}.

\subsection{Counting all incidences on rich circles}
The hypothesis counts circles. A circle with a thousand points counts just once, but contributes a thousand incidences. Moreover, if we raise the richness threshold to a thousand we may no longer be allowed to apply the hypothesis. The following lemma handles both difficulties with a single fixed threshold.

\begin{lemma}\label{lem:heavy}
Fix $k\ge2$ and a finite family of distinct unit circles. For $m$ points let $H$ be the number of their incidences with members of the family containing at least $k$ of the points. Under the hypothesis of Proposition~\ref{prop:transfer},
\begin{equation}\label{eq:richsum}
 k^{B-1}H\le 6C m^2+4m k^{1/\delta+B-2}.
\end{equation}
In particular, if $m\le s$ and $s\ge k^{1/\delta+B-2}$, then $H\le(6C+4)s^2/k^{B-1}$.
\end{lemma}

\begin{proof}
We argue by induction on $m$. If $m\le k^{1/\delta}$, a circle with $r\ge k$ points contributes $r(r-1)\ge rk/2$ ordered pairs. Since a pair occurs at most twice,
\[
 kH\le 4m^2\le4m k^{1/\delta}.
\]
Multiplication by $k^{B-2}$ gives the second term in~\eqref{eq:richsum}.

For $m>k^{1/\delta}$, split the points as evenly as possible into sets of sizes $m_1,m_2$. Keep the same threshold $k$ in both halves. A circle counted at the parent loses fewer than $k$ incidences in each half where it ceases to be rich. Thus, with $H_i$ the corresponding counts on the two halves,
\[
 H\le H_1+H_2+2kM_k(m)\le H_1+H_2+2C m^2/k^{B-1}.
\]
The linear terms in the induction hypothesis add to exactly the required linear term. The quadratic terms leave room for the cost of splitting, since $m_1^2+m_2^2\le 2m^2/3$. This proves~\eqref{eq:richsum}.
\end{proof}

\subsection{A partition crossed by few arcs}
We use the polynomial partitioning method of Guth and Katz~\cite{GK}. Its main input is the ham sandwich theorem of Stone and Tukey~\cite{StoneTukey}. We use the discrete polynomial form stated by Kaplan, Matoušek and Sharir~\cite[Theorem~2.5]{KMS}. Given $r$ finite point sets in the plane, a single nonzero polynomial of degree at most $\lceil\sqrt{2r}\rceil$ bisects them all. Each strict sign contains at most half of each set.

Fix an integer $D\ge1$. Start with $P_0$ and perform $\lceil\log_2 D^2\rceil$ rounds of simultaneous bisection. At round $i$, starting with $i=0$, we have at most $2^i$ sets. Keep both strict signs in each set and put the zeros aside. The product $F$ of the bisecting polynomials has degree $d=O(D)$ by the geometric sum. The parts are indexed by the signs of the factors. There are at most $2D^2$ of them, each of size at most $n/D^2$. A part need not be connected.
\begin{center}\begin{minipage}{\linewidth}\centering
\begin{tikzpicture}[x=.9cm,y=.9cm]
 \fill[sea!10] (0,0) rectangle (2,1.55);
 \draw[slate!45] (-2,-1.55) rectangle (2,1.55);
 \draw[slate] (-2,0)--(2,0) (0,-1.55)--(0,1.55);
 \draw[sea,thick] (0,0) circle (1.24);
 \draw[sea,very thick] (1.24,0) arc (0:90:1.24);
 \foreach \a in {13,27,45,70,110,135,220,327} \fill[ink] (\a:1.24) circle (2.1pt);
 \foreach \a in {0,90,180,270} \fill[rust] (\a:1.24) circle (2.25pt);
 \node[anchor=west,text width=8.75cm,align=left,font=\small,text=slate] at (2.45,0)
 {Two lines give four sign parts. The four marked crossings divide the circle into four arcs. For $k=3$ the circle is rich only in the shaded part.\\[4pt]In general a polynomial of degree $d$ cuts a circle in at most $2d$ points unless it contains the circle.};
\end{tikzpicture}
\end{minipage}\end{center}

On a unit circle the restriction of $F$ is a trigonometric polynomial of degree at most $d$. Multiplying by $e^{id\theta}$ gives a polynomial of degree at most $2d$ in $e^{i\theta}$. Unless the circle lies in the zero set, it has at most $2d$ boundary points. The signs of all the factors stay constant between consecutive zeros. Thus the circle visits $O(D)$ parts and contributes $O(D)$ incidences on the boundary.

At most $d/2$ circles lie entirely in the zero set. Indeed, the polynomial defining each such circle divides $F$. Divide in the vertical coordinate by its monic quadratic equation. The linear remainder vanishes at two ordinates for every abscissa in an open interval, so both coefficients vanish identically. Distinct circles give relatively prime quadratics, since a circle contains no line. Even allowing $n$ incidences on each contained circle, the total boundary cost for our family of $n$ circles is $O(nD)$.

\Needspace{10\baselineskip}
\subsection{Why the critical exponent is three}\label{sec:balance}
\begin{proof}[Proof of Proposition~\ref{prop:transfer}]
Set $s=n/D^2$. In each part call a circle light if it contains fewer than $k$ points there. One circle makes $O(D)$ visits, each light visit costing at most $k$ incidences. For the rich visits apply Lemma~\ref{lem:heavy} in each of the $O(D^2)$ parts. Provided $s\ge k^{1/\delta+B-2}$, this gives
\[
 2U(n)\ll
 \underbrace{knD}_{\text{light visits and boundary}}
 +\underbrace{D^2s^2/k^{B-1}}_{\text{rich visits}}
 =knD+\frac{n^2}{D^2 k^{B-1}},
\]
where the implied constant can depend on $C$.

The two costs balance at $D^3=n/k^B$. Increasing $k$ decreases the number of parts, so more points are available in each part. For large $n$ choose
\[
 k=\lfloor n^{\delta/3}\rfloor,\qquad
 D=\left\lfloor(n/k^B)^{1/3}\right\rfloor .
\]
Both quantities inside the floors tend to infinity. More importantly,
\[
 s\ge n^{1/3}k^{2B/3}
 \ge k^{1/\delta+2B/3}
 \ge k^{1/\delta+B-2}.
\]
The last inequality uses $B\le6$. This verifies the condition for the rich visits. Since each floor costs at most a factor of two for large $n$, we obtain
\[
 U(n)\ll n^{4/3} k^{1-B/3}
 \ll n^{4/3-(B-3)\delta/9}.
\]
This holds for all $n$ after increasing the constant.
\end{proof}

\begin{proof}[Proof of Corollary~\ref{cor:unit}]
At $B=3$ the factor $k$ spent on the light visits cancels the entire gain. With $B=151/50$, Theorem~\ref{thm:numeric} leaves $k^{-1/150}$, giving the saving
\[
 \frac{(B-3)\delta_*}{9}
 =\frac{\delta_*}{450}
 =\frac{1}{3.375\cdot10^{149}}.
\]
\end{proof}

\subsection{How much room is there in the threshold?}\label{sec:room}

The last inequality in the estimate for $s$ is strict at the level of exponents when $3<B<6$. We can use this freedom to absorb a logarithmic loss. For a threshold $k=\lfloor n^{a/3}\rfloor$ the condition on the size of a part is met as soon as
\[
 1/a+2B/3\ge 1/\delta+B-2 .
\]
Thus we may take
\[
 a=(1/\delta+B/3-2)^{-1}>\delta .
\]
We still have $aB<3$ because $1/\delta>2$, so $D$ grows. With this choice the same calculation gives the saving $(B-3)a/9$.

This observation explains a difference between the geometric arguments here and in the Lean formalization. The latter uses a sampled cutting in the tradition of Clarkson and Shor~\cite{CS}, adapting the circle-cutting code of~\cite{OAI}. The bound from that decomposition has a squared logarithmic factor. Since $(B-3)(a-\delta)/9>0$, we have
\[
 (1+\log n)^2 n^{4/3-(B-3)a/9}\ll_{B,\delta} n^{4/3-(B-3)\delta/9}.
\]
Thus both arguments give the exponent in Corollary~\ref{cor:unit}.

\subsection{Incidences of points and unit circles}\label{sec:inc}

The proof of Proposition~\ref{prop:transfer} also works when the numbers of points and circles are different. The next bound has the same form as the one of Chen and Wang~\cite[Theorem~1.3]{CW}, with a larger saving.

\begin{corollary}\label{cor:inc}
Let $n\le m$ and let $c$ be the constant of Corollary~\ref{cor:unit}. Then $n$ points and $m$ distinct unit circles have
\[
 I\ll m+n^{2/3-2c}\,m^{2/3+c}
\]
incidences. The same bound holds for $m$ points and $n$ unit circles. In particular $M_k(N)\ll N^2/k^{3+9c}$ for every $k\ge2$ with $M_k(N)\ge N$.
\end{corollary}

\begin{proof}
A point $p$ lies on the unit circle about $q$ if and only if $q$ lies on the unit circle about $p$. So it is enough to consider $n$ points and $m$ circles. Put $B=151/50$, $\delta=\delta_*$ and $X=n^2/m\le n$. Counting ordered pairs of points gives $I\le m+2n^2$. If $X^{\delta/3}<2$, this is $O(m)$. Otherwise choose
\[
 k=\lfloor X^{\delta/3}\rfloor\ge2,\qquad
 D=\left\lfloor(X/k^B)^{1/3}\right\rfloor\ge1 .
\]
Partition the points as before, with parts of size at most $s=n/D^2$. The $O(D)$ circles contained in the zero set and the boundary points on the other circles contribute $O(nD+mD)=O(mD)$ incidences. The light visits contribute $O(kmD)$. Since $n\le m$ and $k^{1/\delta}\le X^{1/3}\le n^{1/3}$, we have
\[
 s\ge n(k^B/X)^{2/3}=m^{2/3}n^{-1/3}k^{2B/3}\ge n^{1/3}k^{2B/3}
 \ge k^{1/\delta+2B/3}\ge k^{1/\delta+B-2}.
\]
By Theorem~\ref{thm:numeric} and Lemma~\ref{lem:heavy} the rich visits contribute $O(D^2s^2/k^{B-1})$. With our choice of $D$ both costs are $O\bigl((nm)^{2/3}k^{1-B/3}\bigr)$, and $k^{1-B/3}\ll X^{-(B-3)\delta/9}=X^{-c}$. Since $(nm)^{2/3}X^{-c}=n^{2/3-2c}m^{2/3+c}$, this proves the first bound.

Now let $M=M_k(N)\ge N$. Then $kM\ll M+N^{2/3-2c}M^{2/3+c}$. If $k$ exceeds a suitable constant, the first term can be absorbed, and $M\ll N^2/k^{3/(1-3c)}\le N^2/k^{3+9c}$. For bounded $k$ use pair counting.
\end{proof}

\medskip
\noindent It remains to justify the explicit range. The next argument uses the same six-column obstruction as the qualitative proof. The main task will be to control the cost of the partition of the centres.

\Needspace{42\baselineskip}
\appendix
\section{An explicit range for rich circles}\label{app:quant}

We prove Theorem~\ref{thm:numeric}. With $t_*=5\cdot10^{48}$ and $\delta_*=1/(6t_*^3)$, our target is
\[
 M_k(N)\le 4t_*^{210}\,\frac{N^2}{k^{3.02}}
 \qquad(2\le k\le N^{\delta_*}).
\]
To understand the size of the exponent, start with the last step. We want every entry of a six-column table to have height at least $S/4$. If at every place the log moduli are a row term minus a column term, up to errors whose weighted absolute mean for each entry is at most $.002S$, a determinant bounds one of those heights by
\[
 38+90(.002S)=38+.18S.
\]
Thus $S>50\,000$ leaves ample room. The problem is to produce enough entries meeting \emph{both} requirements at once.

Choose a centre according to its degree and then choose two independent uniform neighbours. We will show that the resulting path meets both requirements with probability at least $.2$. The main expense is the number of classes in the second law. We can afford $k^{5t_*^3+1}$ classes because $N\ge k^{6t_*^3}$. The key to staying within this limit is to approximate just three vector-valued tests. This lets us work directly with integrated errors and dispense with rates of convergence in \needA. All terminating decimals in this appendix denote exact rationals.

\step{A guide to the estimates}
The two numbers to watch are the height $h$ of a rotation and its error $E_{pr}$ in the approximation by endpoint terms. We need unusually good control of the error, because the final determinant can involve thirty ratios. Here is how we proceed.
\begin{center}
\small
\begin{tabular}{@{}p{.18\linewidth}p{.77\linewidth}@{}}
\toprule
Sections & What the estimates give us\\
\midrule
\ref{app:windows}--\ref{app:clip} & We restrict attention to an interval of orders at each place. We keep track of the error when an order falls outside this interval.\\[3pt]
\ref{app:vector}--\ref{app:budget} & One partition controls three tests. The two path laws then give the bounds in~\eqref{eq:qbudget} for the discrepancy and the signed score.\\[3pt]
\ref{app:gap}--\ref{app:single} & The discrepancy forces $S>50\,000$. The scores show that more than $82\%$ of $S$ comes from the tails of the intervals.\\[3pt]
\ref{app:rot}--\ref{app:det} & More than one fifth of the paths through a centre satisfy $h\ge S/4$ and $E_{pr}\le .002S$ together. This supplies the table for the determinant.\\
\bottomrule
\end{tabular}
\end{center}

\Needspace{12\baselineskip}
\step{Choosing the graph}
Write $B=3.02$. For $k\le t_*^{200}$ the result follows by counting pairs, since $4k^{B-2}\le4t_*^{210}$. Suppose now that $k\ge t_*^{200}$ and that there are $m\ge N^2/k^B$ distinct rich centres. Retain exactly $k$ incidences at each. Use the maximization of Section~\ref{sec:graph} with $\gamma=.33$, writing $s_0$ for the maximizing value of $|P|/N+|Q|/m$. The two bounds on $L=|E|-|Q|$ give
\[
 s_0^{.17}\ge \frac{k\sqrt m}{8\sqrt2\,N}
 \ge\frac{k^{-.51}}{16},\qquad
 s_0\ge2^{-24}k^{-3},\qquad s_0^\gamma\ge2^{-8}k^{-.99}.
\]
In particular the lower bounds for the degrees and the edge count satisfy
\begin{equation}\label{eq:qdegrees}
 \begin{aligned}
 d_Q&=\frac{L}{ms_0}\ge \frac{ks_0^\gamma}{8}
       \ge \frac{k^{.01}}{2^{11}}\ge10^{90},\\
 d_P&=(m/N)d_Q\ge N/k^4,\qquad
 |E|\ge L\ge 2^{-35}N^2/k^{6.01}\ge N^2/k^7 .
 \end{aligned}
\end{equation}
As in Section~\ref{sec:rows}, every point has degree at most $2N$. Hence $\max_p\mu(p)\le k^8/N$.

\step{Two ways of measuring a set of vertices}
The weights $1/(Ns_0)$ on points and $1/(ms_0)$ on centres have combined total one. Call these the selection weights. Each of the degree measures $\mu,\kappa$ has total one. Put $\eta=1/d_Q$ and $\rho_0=|Q|/|E|\le\eta$. If $U\subseteq P$ and $V\subseteq Q$ have combined selection weight $s$, the maximization and its application to the complements give
\begin{equation}\label{eq:qsel}
 \begin{aligned}
 \omega(U,V)&\le(1-\rho_0)s^{1+\gamma}+|V|/|E|,\\
 (1-\rho_0)s&\le\mu(U)+\kappa(V)-\omega(U,V).
 \end{aligned}
\end{equation}
In particular, writing $D=\mu(U)+\kappa(V)$, we get
$\omega(U,V)\le 1.01D^{1+\gamma}+\eta D$, since
$(1-\rho_0)^{-\gamma}\le1.01$ and $|V|/|E|\le\eta\kappa(V)$.

\step{A common label}
Suppose the labels on the two ends of an edge disagree with probability $\beta$. Let $a$ be the largest selection weight of a label. Summing the first inequality of~\eqref{eq:qsel} over matching classes gives
\[
 1-\beta\le(1-\rho_0)a^\gamma+\rho_0,\qquad
 1-a\le\frac{\beta}{(1-\rho_0)\gamma}.
\]
For the second inequality use $a^\gamma\le1-\gamma(1-a)$. Let $\ell$ be the sum of the two marginal masses missing this label. An edge with just one miss is a disagreement. Apply~\eqref{eq:qsel} to the two sets of misses, of combined selection weight $1-a$, to obtain
\begin{equation*}\tag{L}\label{eq:label}
 \ell\le\beta+2(1-a)+2\eta\ell,\qquad \ell\le8\beta .
\end{equation*}
The same bound holds when we take a label of greatest \emph{marginal} mass, as this minimizes $\ell$. We use this choice throughout, fixing ties once for each labelling.

\subsection{Where accuracy is needed}\label{app:windows}

Specialize the graph as in Section~\ref{sec:grids}. We use the orders, bits and integrals of Section~\ref{sec:orders}. The first path law starts with a uniform edge $pq$ and selects another point at $q$. The second starts with the same edge and selects another centre at $p$ in the class of $q$. Each new choice is uniform and permits repetition. Denote the two expectations by $\E_1,\E_2$. The group $G$ of an edge records the point and the class of the centre.

The second experiment still needs a partition of the centres. Observe that the orders have the same distribution for \emph{every} partition, because their law is obtained from the uniform edge measure. We can therefore fix the medians, windows and test vectors before selecting a partition.

\step{Two cutoffs}
Put
\[
 \tau=10^{-15},\qquad \sigma=10^{-60},\qquad R_0=S+1 .
\]
Take the quantile windows of Section~\ref{sec:cuts} with threshold $\tau$ and padding $100$ at infinite places, zero at finite places. Write $[L,R]$ for the local window, with $L$ now denoting its left endpoint. Call an order typical if it lies in the unpadded interval. At each place the probability of an atypical order is at most $2\tau$. We use three regions.
\begin{itemize}
 \item In the windows $\cC$ we keep both coordinates.
 \item On $\qBnd=\cR\cap\{f\ge\sigma\}$ we keep the majority coordinate.
 \item On $\qF=\cR\cap\{f<\sigma\}$ we use the small-set inequality.
\end{itemize}
Here $\cR$ is the complement of $\cC$. The first two regions have controlled length,
\[
 T:=\int_{\cC}1\le S/\tau+200\le T_0:=R_0/\tau,\qquad
 \int_{\qBnd}1\le S/\sigma .
\]
The last region can have infinite length. There we shall only integrate quantities that decay with the minority or the grid errors.

\step{The price of a grid error}
At an infinite place order the absolute direction cosines of Section~\ref{sec:switch} as $A\ge B'\ge0$ and put $r=B'/A$. If $M=\log(4/A)$, the conditional survival function of the displacement $X$ is
$(1-Ae^s/4)(1-B'e^s/4)$ up to $s=M$, and vanishes thereafter. Subtracting the step $\ind_{\{s<0\}}$ and integrating gives
\[
 \E[X\mid A,B']=M-1-r/2
 =\log4-1+\tfrac12\log(1+r^2)-r/2.
\]
The derivative of this expression in $r$ is $-(1-r)^2/(2(1+r^2))$. The endpoint values lie in $[0,.39)$. Consequently
\[
 0\le\beta_0:=\E X<.39,\quad
 \E X^-\le\sqrt2/4,\quad
 \E|X|=\beta_0+2\E X^-<1.1,
 \qquad a^-:=\max(0,-a).
\]
Here we used the negative tail bound of Section~\ref{sec:switch}.

Write $\Phi(y,y')$ for the number of agreements in the two original coordinates minus one. For an edge $e$ write $\xi_e$ for its failure indicator, so $\iota=\E_\omega\xi_e$. The two tests give
\begin{equation}\label{eq:qgridcost}
 \begin{aligned}
 \int\iota&\le 2.2,&
 I_{\cR}:=\int_{\cR}\iota&\le5\tau,\\
 \int\Phi(p,q)^-&\le .71,&
 \int\Phi(p,q)&=2\beta_0\qquad(pq\in E).
 \end{aligned}
\end{equation}
Indeed each coordinate costs at most $1.1$ per edge. A negative score requires losing an ideal agreement and costs at most $\sqrt2/4$ in each coordinate. The signed errors add, giving $2\beta_0$. These costs occur only at infinite places, whose weights sum to one. On the tails a typical order incurs error at most $(\sqrt2/2)e^{-100}$, while atypical orders contribute at most $2.2\cdot2\tau$ on average. In particular, with $F_e=\int_{\cR}\xi_e$,
\begin{equation}\label{eq:qincident}
 \int_{\cC}\Phi(p,q)\le 2\beta_0+F_{pq},
 \qquad \E_\omega F_e=I_{\cR}.
\end{equation}

\step{Joint misses}
Choose the dominant label in the majority coordinate as in Section~\ref{sec:masses}. At each grid the sum $\ell$ of the marginal miss probabilities and the joint miss probability $j$ satisfy
\[
 \ell\le8(f+\iota),\qquad j=\E_\omega I_pI_q
 \le1.01\ell^{1+\gamma}+\eta\ell,\qquad \ell\le f+\iota+2j .
\]
The first bound follows from~\eqref{eq:label} and the second from~\eqref{eq:qsel}. The third counts edges with one or two misses. These are pointwise inequalities, so we can use the power of $\ell$ before taking the grid expectation.

Suppose $f\le\theta$ with $\sigma\le\theta\le\tau$. For $\iota\le f$ we first have $\ell\le16\theta$. As $16^\gamma<3$ and $\tau^\gamma<1.13\cdot10^{-5}$, the last two estimates give
\[
 (1-2.02(16\theta)^\gamma-2\eta)\ell\le f+\iota,\qquad
 \ell\le1.001(f+\iota).
\]
Now $\ell\le2.002\theta$, so $\ell^\gamma\le1.27\theta^\gamma$ and $\eta\le.001\theta^\gamma$. Substitution gives $j\le1.3\theta^\gamma(f+\iota)$. When $\iota>f$ we use $j\le\ell\le16\iota$. Integrating for $(A,\theta)=(\cR,\tau)$ and $(\qF,\sigma)$ yields
\begin{equation}\label{eq:qj}
 \begin{aligned}
 c_A:=\int_A j&\le1.3\theta^\gamma(S+I_{\cR})+16I_{\cR},\\
 c_{\qF}&\le3\cdot10^{-20}R_0+9\cdot10^{-14}.
 \end{aligned}
\end{equation}
Here $\sigma^\gamma<1.6\cdot10^{-20}$. Every vertex has positive marginal mass, so the bound on $\int\ell$ implies that all individual miss integrals are finite. If all vertices agree in the majority coordinate, all misses and its path score vanish. Every pattern with a miss has $\ell>0$ and therefore finite integrated mass, since there are only finitely many patterns. This justifies the use of the majority score even on $\qF$.

\subsection{What is lost by clipping the orders?}\label{app:clip}

On a path $y$--$x$--$y'$ with distinct ends let $a,b$ be the incident orders and $u,d$ the outer orders of Section~\ref{sec:pathfact}. Thus $u+d=a+b$. We clip every order to $[L,R]$, writing $r^*=\max(L,\min(r,R))$. The equality may then fail. We retain the size of this failure,
\[
 \mathcal D=\av |u^*+d^*-a^*-b^*|.
\]
It will pay for the recovery of the incident orders in Section~\ref{app:turn}. Write $D_+$ for the majority-coordinate score, and put
\[
 \mathcal P=
 \begin{cases}
 D_z+D_w=\Phi(y,y')-\tfrac12(\Phi(y,x)+\Phi(x,y'))&\text{on }\cC,\\
 2D_+&\text{on }\cR .
 \end{cases}
\]
The following estimate applies to either orientation of a path.

\begin{lemma}\label{lem:qclip}
There are nonnegative edge costs $K(e)$ with $\E_\omega K(e)\le12.5\tau$. If the incident edges are $e,e'$ and the ends are distinct, then
\begin{equation}\label{eq:qpath}
 \int\mathcal P+\mathcal D\le K(e)+K(e').
\end{equation}
\end{lemma}

\begin{proof}
\step{Counting disagreements of a single pair}
Let $\Psi$ denote distance to $[L,R]$. For the outer pair put $i=u+X$, $j=d-X$, with $X=0$ at finite places. As we are adding expectations of individual tests, we may use the same variable $X$ in the two marginal formulas. Inside the window the lengths of the two disagreement sets are $R-i^*$ and $j^*-L$. Outside we count the majority disagreement twice. This gives
\[
 R-L-i^*+j^*+2(L-i)_++2(j-R)_+
 =R-L-i+j+\Psi(i)+\Psi(j).
\]
Summing over places and averaging, the contribution of $R-L-i+j$ is $T-2\beta_0$ by the product formula. The same contribution occurs for each incident pair, so it cancels in the path score. With $B_v(a,b)=\E[\Psi(a+X)+\Psi(b-X)]$ we are left with
\[
 \int\mathcal P=\av\big(\tfrac12 B_v(a,a)+\tfrac12 B_v(b,b)-B_v(u,d)\big).
\]

\step{Clipping without shifts}
First put $X=0$. For each of $(r-R)_+$ and $(L-r)_+$ let $p,q$ respectively be its sum on $u,d$ minus its sum on $a,b$. Since the unclipped sums agree, the local contribution including the defect is
\[
 -p-q+|p-q|=-2\min(p,q).
\]
For fixed sum, each of the two positive-part sums increases with the maximum, with slope at most one. At a finite place unequal incident orders give equality of the two maxima, and for equal orders the outer maximum is at least their midpoint. Hence $p,q\ge0$ there.

At infinity $\max(u,d)\ge\max(a,b)-\log2$. For $|a-b|\le\log2$ this follows from the midpoint. Otherwise the larger jump has modulus more than twice the smaller one. Their difference has at least half the larger modulus, giving $u\le\min(a,b)+\log2$. Use $u+d=a+b$ to conclude. Thus $p,q\ge-\log2$. Restoring the shifts now costs at most $4\E|X|$ by the Lipschitz property of $\Psi$, for a total below $2\log2+4.4<6$.

\step{Typical incident orders}
If $a,b$ are typical at an infinite place, the two triangle inequalities give $u\ge L$ and $d\le R$. Therefore $\E\Psi(u+X)\ge\Psi(u)$ and $\E\Psi(d-X)\ge\Psi(d)$ by convexity and $\beta_0\ge0$. The unshifted outer costs cover the defect, since $a,b$ are inside the window. Each shifted incident term costs at most
$\E(-100-X)_+\le(\sqrt2/4)e^{-100}$, using $X\le\log(4\sqrt2)$. We may consequently take
\[
 K(e)=\sum_{v\mid\infty}\alpha_v
 \left(\tfrac{\sqrt2}{2}e^{-100}
       +6\ind_{\{a_{e,v}\ {\rm atypical}\}}\right).
\]
Averaging over edges gives the stated bound.
\end{proof}

\subsection{A partition for the integrated errors}\label{app:vector}

A single real-valued label test describes one grid. We will need only a few integrated errors, which can be encoded as a single vector. The following lemma approximates the vector mean at every centre from a common finite list. Two centres are put in the same class if they choose the same list element.

\begin{lemma}\label{lem:qvec}
Give each point a vector $v_p$ in a real inner product space with $\E_\mu\|v_p\|^2\le3$ and $\|v_p\|\le10^{31}$. Put $m_q=\E[v_p\mid q]$. There is a partition of the centres into $J\le k^{5t_*^3+1}$ classes such that
\[
 \E_\omega\|m_q-\E[m_q\mid G]\|^2\le16/t_*,
 \qquad J/d_P\le k^{5-t_*^3}.
\]
\end{lemma}

\begin{proof}
Write $t=t_*$, $r_p=\|v_p\|$ and $A=\E_\mu r_p^2$. We may assume $A>0$. Start with $v_p=r_pu_p$, taking $u_p=0$ if $r_p=0$. We will successively shorten the $u_p$, always keeping the $r_p$ fixed.

\step{Finding one useful direction}
Under the first law the outer points $p,p'$ have a symmetric distribution with marginal $\mu$. Given $p$, a repeat has probability at most $\eta$. Any specified $p'\ne p$ has conditional probability at most $2/(d_Pd_Q)\le k^4/N$ since there are at most two common centres. While
\[
 \E_\kappa\|\E[r_pu_p\mid q]\|^2>(\eta+2/t)A,
\]
expand the square as $\E_1 r_pr_{p'}\langle u_p,u_{p'}\rangle$. The diagonal contributes at most $\eta A$. Off the diagonal, pairs with $\langle u_p,u_{p'}\rangle\le1/t$ contribute at most $A/t$, by $2r_pr_{p'}\le r_p^2+r_{p'}^2$. On the remaining pairs the integral of $r_pr_{p'}$ exceeds $A/t$, and so does that of $r_p^2$ by symmetry. The off-diagonal atom bound and $|P|\le N$ now give some $z=u_{p'}$ with
\[
 \sum_{p:\ \langle u_p,z\rangle>1/t}\mu(p)r_p^2>A/(k^4t).
\]
Save $z$ and subtract $z/t$ from every $u_p$ in this sum. Each changed squared norm drops by more than $1/t^2$ since $\|z\|\le1$. Thus $\E_\mu r_p^2\|u_p\|^2$ drops by more than $A/(k^4t^3)$ at every step. We save at most $k^4t^3$ directions and change any one vector at most $t^2$ times.

\step{Rounding the means}
Adjoin zero to the list. Write $m_q'= \E[r_pu_p\mid q]$ for the residual mean at termination. At $p$ we removed a nonnegative linear combination of listed vectors with total coefficient at most $tr_p$. Thus $m_q-m_q'$ is $g_q$ times a convex combination of listed vectors, where
$g_q=\lceil t\E[r_p\mid q]\rceil$. We fill any unused weight with zero.

Apply Maurey's empirical method~\cite{Pisier} to approximate the combination by the average of $t^3$ independent draws. The average is unbiased and has mean square error at most $t^{-3}$. After multiplying by $g_q$ the cross term with $m_q'$ has zero mean. Some choice of the draws therefore approximates $m_q$ with squared error at most $\|m_q'\|^2+g_q^2/t^3$. Since $\E_\kappa g_q^2\le2t^2A+2$, the resulting mean square error is at most
\[
 (\eta+2/t)A+2A/t+2/t^3\le16/t .
\]

\step{Counting the classes}
There are at most $k^4t^3+2\le k^5$ listed vectors and at most $1+t\,10^{31}\le k$ integer scales. Even counting ordered lists of draws gives at most $k^{5t^3+1}$ classes. The approximant is constant on each class and hence on $G$. Replacing it by the conditional mean given $G$ can only decrease the error. Finally $d_P\ge N/k^4$ and $N\ge k^{6t^3}$ give the repeat bound.
\end{proof}

\subsection{Which vectors should we approximate?}\label{app:cross}

For a single grid represent a label by its standard basis vector. The inner product of two such vectors records agreement. Let $e_+(y),e_-(y)$ denote the vectors for the majority and minority coordinates. On $\cC$ use their orthogonal sum $e(y)=e_+(y)\oplus e_-(y)$. On $\qBnd$ use just $e(y)=e_+(y)-e_{\rm dom}$, where $e_{\rm dom}$ represents the dominant majority label. The subtraction makes $\|e(y)\|^2=2I_y$ on the boundary region.

For an arbitrary partition put
\[
 M_q=\E[e(p)\mid q],\qquad N_G=\E[e(q)\mid G],\qquad
 \bar M_G=\E[M_q\mid G].
\]
For $A=\cC,\qBnd$ define
\[
 \mathcal E_A=\int_A\E_\omega\|M_q-N_G\|^2,\qquad
 b_A=\int_A\E_\omega\langle M_q-\bar M_G,N_G-e(q)\rangle .
\]
These quantities arise by summing the path scores. For one copy of each chosen coordinate the two outer inner products average to $\E_\omega(\|M_q\|^2+\|N_G\|^2)$, and the incident terms subtract $2\E_\omega\langle M_q,e(q)\rangle$. Completing the square gives
\begin{align*}
 &\E_\omega\big(\|M_q\|^2+\|N_G\|^2-2\langle M_q,e(q)\rangle\big)\\
 &\qquad=\E_\omega\big(\|M_q-N_G\|^2+
          2\langle M_q-\bar M_G,N_G-e(q)\rangle\big).
\end{align*}
Here $\E[e(q)\mid G]=N_G$. Subtracting the same vector from every label on $\qBnd$ leaves the summed expression unchanged since the two incident edges have the same marginal law. Consequently
\begin{equation}\label{eq:qidentity}
 \begin{aligned}
 \sum_{i=1}^2\int_{\cC}\E_i\mathcal P&=\mathcal E_{\cC}+2b_{\cC},\\
 \sum_{i=1}^2\int_{\qBnd}\E_i\mathcal P&=2\mathcal E_{\qBnd}+4b_{\qBnd}.
 \end{aligned}
\end{equation}

\step{A second test for the minority coordinate}
The central region has length up to $T_0=(S+1)/\tau$. Applying Cauchy--Schwarz to two unrestricted vectors there would cost too much. We need a small set of marked vertices that meets every edge on which the minority labels agree.

For each minority labelling choose such a set of least combined marginal mass, with indicator $\chi_y$. This finite choice depends only on the equality pattern of the minority labels. To bound its cost we exhibit a possible cover. At finite places the vertices missing the dominant majority label give a cover almost everywhere, by consistency. At infinity mark everyone for $|s-m_v|\le\log64$. Otherwise move the majority level by $\log64$ towards $m_v$, leaving the minority grid fixed, and mark those missing the dominant label of the new majority grid. This divides the majority mesh by $64$. An edge agreeing in both these grids would have the product of its two coordinate distances at most $32/64<1$, contrary to~\eqref{eq:recip}. Thus the indicated set is a cover for any rotation and translation of the new majority grid.

The shifted ranges on the two sides of the median are disjoint. Integrating the comparison with this cover, using $\ell\le8(f+\iota)$ and~\eqref{eq:qgridcost}, gives
\[
 \int_{\cC}\E_\omega(\chi_p+\chi_q)
 \le8(S+2.2)+4\log64<35R_0 .
\]
The term $4\log64$ pays for both endpoints in the band around the median.

\step{One application of the partition lemma}
Apply Lemma~\ref{lem:qvec} to the orthogonal sum of three functions of the grid and level,
\[
 v_p=\left(\frac{\ind_{\cC}e(p)}{\sqrt{T_0}},\
 \frac{\ind_{\cC}\chi_p e_-(p)}{\sqrt{100R_0}},\
 \frac{\ind_{\qBnd}e(p)}{\sqrt{100R_0}}\right).
\]
Their squared norms are integrated over levels, places and grids. One can equivalently use a finite Euclidean space by indexing the coordinates by the possible label patterns and multiplying by the square roots of their integrated masses. We have
$\int_{\qBnd}\ell\le8(S+I_{\cR})\le8R_0$. Thus the mean square is at most $2+.35+.16<3$, and each squared norm is bounded by $2+1/(100\tau)+2/(100\sigma)<10^{62}$.

Fix the resulting partition. After undoing the scaling, the root mean square errors of replacing the neighbourhood means by their group means in the three components are at most
\[
 4\sqrt{T_0/t_*},\qquad 40\sqrt{R_0/t_*},\qquad
 40\sqrt{R_0/t_*},
\]
respectively. We also have $J/d_P\le10^{-90}$.

\subsection{The discrepancy and the clipping error}\label{app:budget}

\step{The cost of the partition}
In $-b_{\cC}$ the term involving $N_G$ has mean zero given $G$. We must therefore test the error $M_q-\bar M_G$ against $e(q)$. In the majority component subtract $e_{\rm dom}$ from the test, which also leaves the mean unchanged. Its integrated mean square is at most $16(S+2.2)\le36R_0$.

Split the minority component according to $\chi_q$. On $\chi_q=1$ the test has integrated mean square at most $35R_0$. On $\chi_q=0$ we may bound the inner product from above by keeping only the marked point vectors $\chi_p e_-(p)$ in the difference of the means. Indeed the unmarked vectors at neighbours of $q$ pair to zero with $e_-(q)$ by the cover property. Their group mean pairs nonnegatively and is subtracted. Here the test has squared norm integral at most $T_0$.

Using the three approximation bounds and Cauchy--Schwarz, we obtain
\[
 -b_{\cC}\le\frac{4(6+\sqrt{35}+10)R_0}{\sqrt{t_*\tau}},\qquad
 |b_{\qBnd}|\le160R_0/\sqrt{t_*}.
\]
For the second estimate we used $\int_{\qBnd}\E_\kappa\|e(q)\|^2\le16R_0$. Both $-2b_{\cC}-4b_{\qBnd}$ and $-4b_{\qBnd}$ are at most $3\cdot10^{-15}R_0$.

\step{Adding the two laws}
We need the defect only for the first law. For repeated endpoints set $u^*=R,d^*=L$ in $\mathcal D$, giving $\mathcal D\le T$. Write $\Delta=\E_1\mathcal D$. For a path $y$--$x$--$y'$ with either orientation, define its contribution from the far region by the lower estimate
\[
 \int_{\qF}\mathcal P\ \ge\
 \int_{\qF}\big(2I_x-I_y-I_{y'}-2I_xI_y-2I_xI_{y'}\big),
\]
which follows from~\eqref{eq:linear}. Add the two path expectations of this lower bound. The linear terms cancel because the first law puts the centre in the middle and the second puts the point there. Each of the four incident edges has law $\omega$. The sum is therefore $-8c_{\qF}$.

To justify using the full laws, insert the lower bound before restoring repeats. On a repeat its integrand is at most $2I_x$. The central score is at most two per level, and the boundary score is also at most two. Including the defect, we can thus pay for a repeat by
\[
 3(T+S/\sigma)+2\int_{\qF} I_x.
\]
Only the middle vertex appears. By~\eqref{eq:rep} and the integrated bound on $\ell$, the total cost of repeats is at most
\[
 (\eta+J/d_P)\big(3(T+S/\sigma)+16(S+I_{\cR})\big)<10^{-28}R_0 .
\]
No path probabilities have been renormalized. Lemma~\ref{lem:qclip} costs at most $25\tau$ for each law. Combining it with~\eqref{eq:qidentity} yields
\[
 \mathcal E_{\cC}+\Delta+2\mathcal E_{\qBnd}
 \le 8c_{\qF}+50\tau+10^{-28}R_0-2b_{\cC}-4b_{\qBnd}.
\]

\step{The signed score}
For the second estimate leave the outer scores in $\cC$ unexpanded. Put $L_s=\sum_{i=1}^2\int_{\cC}\E_i\Phi(y,y')$. The two central path scores sum in expectation and integral to $L_s-2\int_{\cC}\E_\omega\Phi(p,q)$. By~\eqref{eq:qincident} restoring the incident scores costs at most $4\beta_0+2I_{\cR}$. Thus
\[
 L_s+\Delta+2\mathcal E_{\qBnd}
 \le 4\beta_0+60\tau+8c_{\qF}+10^{-28}R_0-4b_{\qBnd}.
\]
Dropping nonnegative terms and substituting~\eqref{eq:qj} gives the two estimates we shall use,

\begin{equation}\label{eq:qbudget}
 \boxed{\displaystyle\begin{aligned}
 \mathcal E_{\cC}+\Delta&\le4\cdot10^{-15}R_0+10^{-11},\\
 L_s&\le4\beta_0+4\cdot10^{-15}R_0+10^{-11}.
 \end{aligned}}
\end{equation}

\subsection{How large must the scale be?}\label{app:gap}
The argument in Section~\ref{sec:geometry} uses a bounded region whose size depends on the proposed upper bound for $S$. Here we normalize at a small quantile of the radii instead. This gives a lower bound independent of $S$.

\begin{lemma}
The infinite places contribute more than $3\cdot10^{-10}$ to $\mathcal E_{\cC}$. Hence $S>50\,000$.
\end{lemma}
\begin{proof}
Suppose the first claim fails. Sample an infinite place with its weight and a group $G$ with its edge mass. We can fix both so the mean integrated squared discrepancy is at most $4\cdot10^{-10}$ and the fraction of atypical orders is less than $.0001$. Indeed the sum of the Markov bounds is at most $.75+2\tau/.0001<1$.

Translate the point of $G$ to zero in the two coordinates. The centres are $(c,1/c)$ with law $\nu$. A neighbour $(z,w)$ with law $P_c$ satisfies
\[
 w=\frac1c+\frac1{z-c}=\frac{z}{c(z-c)}.
\]
Let $e_c^2$ be the integral over the padded window of the sum of the two squared discrepancies between the label distributions of $P_c$ and $\nu$. Thus $\E_\nu e_c^2\le4\cdot10^{-10}$. Among the lowest $.0006$ fraction of $|c|$ choose a typical centre $c_0$ with $e_{c_0}\le10^{-3}$. Indeed the mass with $e_c>10^{-3}$ is at most $.0004$ and the atypical mass is less than $.0001$. We may split an atom at the quantile. Rescale reciprocally to make $|c_0|=1$. Then $\nu\{|c|<1\}\le.0006$.

\step{Transferring a disk}
In either coordinate consider a band of meshes $[l,2l]$ within the padded window. A disk of radius $r$ under either measure has mass at most that of the concentric disk of radius $r+2\sqrt2 l$ under the other, plus
\[
 (2+2r/l)\,e_c/\sqrt{\log 2}.
\]
The band occupies an interval of levels of length $\log 2$. Thus some grid in this band has squared discrepancy at most $e_c^2/\log 2$. Every cell meeting the disk lies inside its stated enlargement. Use Cauchy--Schwarz on the at most $(2+2r/l)^2$ cells meeting the disk. For the original order $a$ of $c_0$ the meshes after scaling are $4e^{a-s},4e^{s-a}$. All the bands used below lie within $100$ of $a$ and hence in the common window for $G$.

\step{Finding a bounded annulus}
Transfer $P_{c_0}(|z|\le.8)$ to $\nu(|c|<1)$ with $l=.06$, then $\nu(|1/c|\le1/3)$ to $P_{c_0}(|w|<.44)$ with $l=.035$. The latter event implies $|z|<.8$ by $|z|\le|w|(|z|+1)$. Here $|z|\le |w|/(1-|w|)$ if $|w|<1$. The errors sum to at most $51\cdot10^{-3}/\sqrt{\log2}<.062$. Hence $A=\{1\le |c|\le3\}$ has mass greater than $.93$.

\step{Counting close pairs}
For $c\in A$ transfer $\nu(|c'-c|\le.38)$ to $P_c(|z-c|<.437)$ with $l=.02$, and $\nu(|1/c'|\le1)$ to $P_c(|w|<1.23)$ with $l=.08$. The target events are disjoint since $|z-c|<.437$ implies $|w|\ge1/|z-c|-1/|c|>1/.437-1>1.28$. As $\nu(|1/c'|\le1)\ge1-.0006$, the two transfers give an upper bound $.0006+67e_c/\sqrt{\log2}$ for the first source mass. Averaging over $c\in A$ with its original weight and using Cauchy--Schwarz, the probability of two independent centres in $A$ within $.38$ is at most
$.0006+67\sqrt{4\cdot10^{-10}/\log2}<.0023$.
Yet it is at least $.93^2(.19/3.19)^2>.003$. Indeed integrate the square of $\nu(A\cap D(y,.19))$ over the disk of radius $3.19$. The integral of the square is at least $(\pi\cdot.19^2\nu(A))^2/(\pi\cdot3.19^2)$ by Cauchy--Schwarz and at most the close-pair probability times $\pi\cdot.19^2$ by disk intersection. This proves the first claim, and~\eqref{eq:qbudget} gives the second.
\end{proof}

\subsection{Recovering the difference of two orders}\label{app:turn}
Write $u_0=S/50\,000>1$. By~\eqref{eq:qbudget}, $\mathcal E_{\cC}+\Delta<4\cdot10^{-10}u_0$ and $L_s<1.6u_0$. At a grid in $\cC$, keep $xq$ fixed and average the outer score $\Phi$ over the second draw in each law. Call the resulting functions $w_1(xq),w_2(xq)$. The bound for $L_s$ controls only their signed sum. To get an absolute bound for $w_1$ we first show that neither score can have a large negative part.

\step{Edges with a negative score}
Work at a centre for the first law, or in a group for the second. Split the edges by their bits into a smaller class $A$ of relative size $b\le1/2$ and the rest $B'$. Let $a,d$ be the inconsistent masses in the two classes, measured relative to the whole block. For either score $w$ put $N_A=\E[\ind_A w^-]$ and similarly $N_{B'}$ within the block. We have
\[
 N_A\ge b(1-2b)-2(1-b)a-2bd,\qquad
 N_{B'}\le b(1-b)+2(1-b)d .
\]
Indeed consistent cross pairs score $-1$, a failed cross pair changes this by at most two, and pairs in $A^2$ cost at most $b^2$. A negative score in $(B')^2$ needs an inconsistent edge. Multiply the second bound by $1-2b$ and subtract $1-b$ times the first. The main terms cancel. With $k_*=(2-b)\ind_A+2b\ind_{B'}$ this gives
\[
 \E w^-\le\E k_* w^-+2(a+d),\qquad \E k_*^2=4b-3b^3\le4b.
\]
The weighted average of the local minorities is at most $f$, since each block could predict the global majority bit.

The gain here is that $\E k_*^2$ scales with the minority fraction. Using the weight $1$ would introduce the full length $T$ into the next application of Cauchy--Schwarz.

Now $w_1=\langle e(x),M_q-N_G\rangle+r_G$, with $r_G$ the mean of $\Phi(x,q')$ in $G$. For $w_2$ use $e(q),N_G-M_q$ and the incident mean at $q$. These identities follow by adding and subtracting one inner product. Each residual has integrated mean negative part at most $.71$ by~\eqref{eq:qgridcost} and Jensen's inequality. The integrated second moment of $k_*$ is at most $4S$, and $\|e(y)\|^2=2$ on $\cC$. Thus Cauchy--Schwarz controls the inner product term by $\sqrt{4S}\sqrt{2\mathcal E_{\cC}}$. Using $k_*\le2$ on the residual and integrating the error $2(a+d)$ gives
\[
 \int_{\cC}\E_\omega w_i^-\le\sqrt{8S\mathcal E_{\cC}}+2(.71)+2(2.2)<6u_0 .
\]
Since $|w_1|=w_1+2w_1^-$ and $-w_2\le w_2^-$, we conclude
\[
 \int_{\cC}\E_\omega |w_1|\le L_s+6u_0+12u_0<20u_0.
\]

\step{Counting opposite bits}
Let $D_1$ be the probability of opposite bits in the first law. Return to the orders $a,b,u,d$ of Section~\ref{app:clip}. For two consistent edges with bits $Y,Y'$ write $r,c$ for the outer row and column agreements. If $Y=0$ then $c=1-Y'$, and if $Y=1$ then $r=Y'$. In both cases
\[
 (1-2Y)\Phi=r+1-c-2Y'.
\]
If either edge fails, the absolute error is at most two. Inside one window, replace $r,c$ by their ideal tests and integrate. The right side becomes
\[
 u^*+d^*-2b^*=(a^*-b^*)+(u^*+d^*-a^*-b^*).
\]
The two outer tests cost at most $2.2$ in total, and failures of the two incident edges cost at most $2(4.4)$. On repeats both sides of the original identity integrate to $L+R-2a^*$ without error, exactly as prescribed in the definition of $\mathcal D$.

Condition on the first edge. Now $1-2Y$ is fixed at each level, so the left side averages to $(1-2Y)w_1$. The first term on the right averages to $a^*-m_q^*$, where $m_q^*=\E[b^*\mid q]$ at the given place. The absolute value of the second term is charged to $\mathcal D$. Taking absolute values and then averaging gives
\[
 \av\E_1|a^*-m_q^*|\le\Delta+11+\int_{\cC}\E_\omega|w_1|.
\]
The two orders are identically distributed given $q$. At each place the clipped orders differ by the length of the levels in the window with opposite bits. Hence
\[
 \int_{\cC}D_1=\av\E_1|a^*-b^*|\le2(\Delta+11+20u_0)<63u_0 .
\]

\subsection{Most of the minority mass lies in the tails}\label{app:single}
We give a numerical version of Lemma~\ref{lem:mark}. The point of counting all label classes together is to avoid a large expansion constant. Let $Z_1$ denote the probability of double agreement in the first law. We show that at each grid
\begin{equation}\label{eq:qgrid}
 f\le64Z_1+49(D_1+\iota).
\end{equation}

As in Section~\ref{sec:one}, predict the majority at each centre and call an edge bad if its prediction fails or it is inconsistent. The bad mass is at most $e=D_1+\iota$. After interchanging names let the centres predicting one have mass $y\le1/2$. Then $f\le y+D_1$.

\step{The mass crossing the cuts}
In the coordinate for bit zero let $U_j$ be all points of label $j$ and $V_j$ the centres of label $j$ predicting zero. Write $s_j$ for their combined selection weight, as in~\eqref{eq:qsel}. Put $p_j$ equal to the mass of good edges from centres predicting one to $U_j$. Given such a centre, two good neighbours in $U_j$ share both labels. If $p_{qj}$ are the corresponding conditional masses, set to zero at the other centres, then
\[
 \|p\|_2^2=\sum_j(\E_\kappa p_{qj})^2\le y\E_\kappa\sum_jp_{qj}^2\le yZ_1 .
\]
A good edge from a centre predicting zero joins equal labels in this coordinate. It cannot cross the cut $U_j\cup V_j$. The good crossings therefore have mass exactly $p_j$. Write $e_j$ for its bad crossing mass. Then $e_j\le e$ and $\sum_j e_j\le2e$. Apply~\eqref{eq:qsel} on both sides of the cut to get
\[
 p_j+e_j\ge(1-\rho_0)g(s_j),\qquad
 g(s)=1-s^{1+\gamma}-(1-s)^{1+\gamma}.
\]
The function $g$ is symmetric and concave, with $g(1/4)>.15$.

\step{Small and large classes}
If all $s_j\le3/4$, concavity between $0$ and $3/4$ gives $p_j+e_j\ge.19s_j$. Thus $\|p\|_2+2e\ge.19\|s\|_2$. The matching rectangles contain the good edges predicting zero. Thus by~\eqref{eq:qsel} and concavity of $x^\gamma$, using the weights $s_j$ and putting any remaining weight at zero,
\[
 .5-e-\rho_0\le\sum_j s_j^{1+\gamma}\le\Big(\sum_j s_j^2\Big)^\gamma .
\]
So $\|p\|_2+3e\ge.19(.499-e)_+^{1/(2\gamma)}+e>1/16$. The last expression is increasing for $e\ge0$, since $.19/(2\gamma)<1$.

If $s_j>3/4$ instead, concavity between $3/4$ and $1$ gives $p_j+e\ge.59(1-s_j)$. The complementary centre mass $r\ge y$ satisfies $(1-\eta)r\le p_j+e+(1-s_j)^{1+\gamma}$ by counting crossings and applying~\eqref{eq:qsel} inside the complement.

\step{Returning to the minority}
In the large-class case $r\ge y$ and $(1-\eta)y\le(1+1/.59)(p_j+e)$. In the small-class case use $y/8\le1/16$. In either case $y/8\le\sqrt{y Z_1}+3e$. Since $8\sqrt{yZ_1}\le y/2+32Z_1$, this proves~\eqref{eq:qgrid}. On consistent paths $\Phi$ is double agreement minus opposition. In general the double-agreement indicator is at most $\Phi$ plus the opposition indicator plus the indicator of at least one failure. Hence $Z_1\le D_1+\E_\omega|w_1|+2\iota$. We conclude
\[
 \int_{\cC} f\le(113\cdot63+64\cdot20+177\cdot2.2)u_0<9000u_0,\qquad
 S_{\cR}:=\int_{\cR}f>.82S .
\]

\subsection{How often is a rotation usable?}\label{app:rot}

The two edges in a rotation share a centre. On the tails we approximate the log modulus of an edge by a sum of endpoint terms. The centre term cancels in the difference. Inside the windows we pay for the levels at which the two bits differ.

We now use the notation of Section~\ref{sec:half} on the tails alone. In the rest of this appendix put
\[
 H_y=\int_{\cR}I_y,\qquad C_{pq}=\int_{\cR}I_pI_q,\qquad
 A_P=\E_\mu H_p,\qquad A_Q=\E_\kappa H_q .
\]
Take independent neighbours $p,r$ at $q$ in the first law. Write $\lambda=d_{pq}/d_{rq}$. We work with the logarithm itself here, so the signed potential has the opposite sign to the one in Section~\ref{sec:half}. With $\zeta=\ind_{\{s<m_v\}}$ put
\[
 U_{p,v}=-\int_{\cR,v}(1-2\zeta)I_p,\qquad
 E_{pr}=\av\big|\log|\lambda|_v-U_{p,v}+U_{r,v}\big| .
\]
The witness $q$ in $E_{pr}$ is implicit. Call a path \emph{usable} if
\[
 h(\lambda)\ge S/4,\qquad E_{pr}\le.002S .
\]
We show that the probability of a usable path exceeds $.2$.

\step{Controlling the error}
On the tails the prediction of $Y_{pq}$ is $\zeta+(1-2\zeta)(I_p+I_q)$. Its error is at most $2I_pI_q+\xi_{pq}$ by the three cases of Section~\ref{sec:masses}. The absolute error of predicting $|Y_{pq}-\zeta|$ by $I_p+I_q$ satisfies the same bound. Consequently
\[
 |A_P+A_Q-S_{\cR}|\le 2(c_{\cR}+I_{\cR})<3u_0,
 \qquad A_P+A_Q\le8(S+I_{\cR}).
\]
Here $c_{\cR}<.74u_0$ follows from~\eqref{eq:qj} and $S>50\,000$.

For clarity, at a place $v$ put
\[
 V_{q,v}=-\int_{\cR,v}(1-2\zeta)I_q-m_v+\int_{\cC,v}\zeta,\qquad
 A_{pq,v}=\int_{\cC,v}Y_{pq}.
\]
Since $\int_{\R,v}(Y_{pq}-\zeta)=a_{pq,v}-m_v$, the signed tail prediction gives
\[
 \av\big|\log|d_{pq}|_v-U_{p,v}-V_{q,v}+A_{pq,v}\big|
 \le 2C_{pq}+F_{pq}.
\]
Subtract the two predictions at $q$. The average of $\sum_v\alpha_v|A_{pq,v}-A_{rq,v}|$ is precisely $\int_{\cC}D_1$, since the two bit functions are nested steps. By Section~\ref{app:turn},
\begin{equation}\label{eq:qerror}
 \E_1 E_{pr}\le63u_0+4(c_{\cR}+I_{\cR})\le68u_0 .
\end{equation}

\step{Restoring the outer scores}
We need $H_p$ to be comparable to $H_q$. For either law put $W_i=\int_{\cC}w_i$ on the first edge. On a path $y$--$x$--$y'$ define the auxiliary quantity
\[
 B_{\rm path}=
 \begin{cases}
 \displaystyle\int_{\cR}D_+&y\ne y',\\
 H_x&y=y'.
 \end{cases}
\]
On a repeat we use the middle vertex, exactly the vertex to which the degree estimate~\eqref{eq:rep} applies. Write $\bar B_i$ for the conditional mean given the first edge. We claim
\begin{equation}\label{eq:qrestore}
 W_i+2\bar B_i\le K_i,\qquad K_i\ge0,\qquad \E_\omega K_i\le u_0.
\end{equation}
For distinct ends restore the incident scores in~\eqref{eq:qpath} using~\eqref{eq:qincident}. This costs at most $2\beta_0+(F_e+F_{e'})/2$ in addition to $K(e)+K(e')$. On a repeat the outer central score integrates to $T$, so add $\ind_{\{y=y'\}}(T+2H_x)$ to these nonnegative costs. Taking the conditional expectation gives $K_i$. Its mean is bounded by
\[
 25\tau+2\beta_0+I_{\cR}
 +(\eta+J/d_P)\big(T+16(S+I_{\cR})\big)\le u_0 ,
\]
where we used $T\le S/\tau+200$, $S=50\,000u_0$ and $\eta+J/d_P\le2\cdot10^{-90}$.

\step{Comparing the endpoint masses}
For both kinds of path we have
\[
 2B_{\rm path}\ge 2H_x-H_y-H_{y'}-2C_{xy}-2C_{xy'} .
\]
For distinct ends this follows from~\eqref{eq:linear}, and for repeats it follows immediately from $B_{\rm path}=H_x$. Here $C_{xy}$ is symmetric in its two endpoints. Average over the second step of the first law, starting with $pq$. Put
\[
 Z_0=H_p+\E[H_r\mid q]-2H_q.
\]
By~\eqref{eq:qrestore} we obtain
\[
 W_1\le Z_0+R_1,\qquad
 R_1=K_1+2C_{pq}+2\E[C_{rq}\mid q]\ge0,\qquad
 \E_\omega R_1\le u_0+4c_{\cR}\le5u_0.
\]
For the second law the corresponding expression is $H_q+\E[H_{q'}\mid G]-2H_p$. Its mean is the negative of $\E_\omega Z_0$, and the error has the same bound.

Since $\E_\omega W_i^-\le6u_0$, the two comparisons give
$2|A_P-A_Q|\le11u_0$ and $\E_\omega Z_0^-\le11u_0$. Thus $\E_\omega|Z_0|\le33u_0$. Conditioning $Z_0$ on $q$ gives
\[
 \E_\kappa|\E[H_p\mid q]-H_q|\le\tfrac12\E_\omega|Z_0|,\qquad
 \E_\omega|H_p-H_q|\le\tfrac32\E_\omega|Z_0|\le50u_0 .
\]

\subsection{From average bounds to one table}\label{app:choice}

\step{Why a lower bound in mean suffices}
Apply~\eqref{eq:label} to the binary labels $\ind_{\{H_y>s\}}$ and integrate in $s$. As in Section~\ref{sec:half}, a median $M$ of the mixture of the two endpoint laws gives
\[
 \E_\mu|H_p-A_P|\le2\E_\mu|H_p-M|
 \le16\E_\omega|H_p-H_q|\le800u_0,\qquad
 |A_P-S_{\cR}/2|\le5u_0 .
\]
The last bound uses the estimates for the sum and difference of $A_P,A_Q$.

Put $h=h(\lambda)$ and $H'=(H_p+H_r)/2$. Since $\sum_v\alpha_v|U_{p,v}|\le H_p$, the product formula gives $2h\le 2H'+E_{pr}$. For the opposite direction use the pointwise inequality for $2I_q$ in Section~\ref{sec:table}. A failure of either edge can cost one in comparing the disagreements with opposite bits. Integrating on the tails and enlarging the integral of $|Y_{pq}-Y_{rq}|$ to all levels gives
\[
 2H_q\le 2h+2C_{pq}+F_{pq}+2C_{rq}+F_{rq}+2B_{\rm path}.
\]
This remains true on repeats by the definition of $B_{\rm path}$. From~\eqref{eq:qrestore},
$\E_1 B_{\rm path}\le(u_0+6u_0)/2\le4u_0$. We conclude that
\[
 \E_1 h\ge A_Q-2c_{\cR}-2I_{\cR}-4u_0 .
\]
The one-sided estimate $2(h-H')_+\le E_{pr}$ now provides the other half of the absolute deviation bound, since $\E_1H'=A_P$. By~\eqref{eq:qerror},
\[
 \E_1|h-H'|=2\E_1(h-H')_++A_P-\E_1h
 \le(68+6+2+4)u_0=80u_0.
\]
It follows that $\E_1|h-S_{\cR}/2|\le885u_0$. Since $S_{\cR}>.82S$, a height below $S/4$ misses $S_{\cR}/2$ by more than $8000u_0$. Also $.002S=100u_0$. Markov's inequality bounds the probability of an unusable path by
\[
 \frac{68}{100}+\frac{885}{8000}<.8 .
\]

\step{Retaining the same six columns}
Mark $(p,r)$ if some $q$ witnesses a usable path. Repeats have height zero. Conditional on the column $r$, the path law chooses $q$ uniformly among its incident centres, then $p$ uniformly at $q$. The columns with conditional success probability at least $.1$ have total marginal mass at least $.1$. By the atom bound following~\eqref{eq:qdegrees} there are at least $N/k^9$ such columns.

Fix one of them, $r$. Count a centre at $r$ if its neighbours include at least $514$ points that are either $r$ itself or successful rows for this particular centre and column. An uncounted centre has conditional success probability at most $514/d_Q<.01$. Consequently the counted centres form at least a $.09$ fraction of the neighbours of $r$, and there are at least $d_P/16$ of them.

For any nonzero polynomial of degree at most $256$, at most $256$ counted centres are exceptional in Section~\ref{sec:rows}. Each of the others has at most $512$ neighbours on the curve. Thus we can choose a successful row off the curve different from $r$ at each nonexceptional centre. A row so chosen occurs at most twice. Since $d_P\ge8192$ this gives at least
\[
 \tfrac12(d_P/16-256)\ge d_P/64\ge N/k^6
\]
distinct marked rows off the curve for each candidate column.

Use the dimension argument of Section~\ref{sec:select}. While the chosen rows fail to detect degree $256$, take a nonzero polynomial vanishing on them. Each remaining column has at least $N/k^6$ available rows off its zero set. By averaging we can add one such row and retain a fraction at least $k^{-6}$ of the columns. Each step raises the rank of evaluation, so after at most $33\,153$ steps the rows detect degree $256$ and the number of remaining columns is at least
\[
 \frac{N}{k^{9+6\cdot33\,153}}\ge6 .
\]
Choose six distinct columns. Each entry can have its own witness, since we have already secured the same columns for all rows.

\subsection{A determinant that cancels the endpoint terms}\label{app:det}
Section~\ref{sec:chord} gives a relation among the thirty columns of ordered ratios. To keep the constants small we use the minors of this matrix directly. Every determinant term uses each selected ratio column exactly once.

Write $p_i$ for the selected row points and $r_j$ for the six column points. From the definition of $E_{pr}$ in Section~\ref{app:rot}, the table has the form
\[
 \log|\lambda_{ij}|_v=U_{p_i,v}-U_{r_j,v}+\varepsilon_{ijv},\qquad
 \av|\varepsilon_{ijv}|\le E_0:=.002S .
\]
The endpoint terms are fixed independently of the witnesses. We extend the potentials and errors by zero outside the chosen list of places, where every edge ratio has modulus one. Every entry has height at least $S/4$.

\step{Two sums of minors}
Use the unnormalized ratio matrix $R_{i,jk}=\lambda_{ij}/\lambda_{ik}$ in Section~\ref{sec:chord}. Choose a minimally dependent set of $m\le30$ columns and $m-1$ independent rows of this submatrix. Take the signed maximal minors as the coefficients $c_{jk}$ of the relation, zero elsewhere. These coefficients are in $\K$, and the relation holds on every row by the rank. By~\eqref{eq:skew}, $C^{\mathsf T}=-C$ and $CL=0$. In particular the selected columns come in reversed pairs.

As in Section~\ref{sec:end}, minimality gives a row $i$ and index $j$ with
\[
 A=\sum_{k\ne j}c_{jk}R_{i,jk}\ne0,\quad
 B'=\sum_{k\ne j}c_{kj}R_{i,kj}\ne0,\quad
 \lambda_{ij}^2=A/B'.
\]
Both sums consist of terms from the expansion along the last row of the same determinant. Its list $\mathcal I$ of $m$ rows consists of the chosen $m-1$ rows followed by row $i$, allowing repetition.

\step{Bounding both sums together}
In each determinant product the row potential cancels inside each ratio. The column potentials cancel since $(j,k)$ and $(k,j)$ occur equally often. At a place $v$ the log modulus of any such product is therefore at most $\sum_{a\in\mathcal I}\sum_{l=1}^6|\varepsilon_{alv}|$. There are at most $m!$ terms in either sum. The product formula for $B'$ gives
\[
 2h(\lambda_{ij})=\av\log\max\{|A|_v,|B'|_v\}
 \le\log(30!)+6mE_0 .
\]
Indeed $\log^+|A/B'|_v=\log\max(|A|_v,|B'|_v)-\log|B'|_v$. The factorial costs only at infinite places, and the list of $m$ rows contributes at most $6m$ absolute errors. Since $\log(30!)<76$, we conclude
\[
 \boxed{\displaystyle S/4\le h(\lambda_{ij})\le38+90E_0=38+.18S<S/4,}
\]
since $S>50\,000$. This contradiction proves Theorem~\ref{thm:numeric}. Proposition~\ref{prop:transfer} now gives Corollary~\ref{cor:unit}.\hfill$\square$

\pdfbookmark[1]{Formal verification}{formalnote}
\section*{Formal verification}
\phantomsection\label{sec:formal}
The formalization uses Lean~4.37.1 and Mathlib v4.37.1~\cite{Lean,Mathlib}. The proofs contain no placeholders and depend only on the standard axioms of Lean. The three main statements can be found under the following names.
\begin{center}\small
\begin{tabular}{@{}ll@{}}
\toprule
Result & Lean declaration\\
\midrule
Theorem~\ref{thm:main} & \texttt{RichCircles.allRichCentres}\\
Theorem~\ref{thm:numeric} & \texttt{RichCircles.Quant.quantitative\_all\_centres}\\
Corollary~\ref{cor:unit} & \texttt{RichCircles.Quant.unit\_distance\_explicit}\\
\bottomrule
\end{tabular}
\end{center}
The proof of \texttt{integrated\_estimates} constructs the required tests and verifies the path estimates on the incidence graph itself. The file \texttt{QuantCheck.lean} spells out the numerical statements using finite sets of complex points. The file \texttt{PlainCheck.lean} does the same for Theorem~\ref{thm:main}. Corollary~\ref{cor:inc} is not part of the formalization.

The complete source files, together with
instructions for reproducing the verification, are
available at
\url{https://doi.org/10.5281/zenodo.25745050}.

\Needspace{10\baselineskip}
\pdfbookmark[1]{Acknowledgements}{acknote}
\section*{Acknowledgements}
The author acknowledges support from an NSERC Discovery Grant and from the National Research, Development and Innovation Office of Hungary through grant ADVANCED~156884.

\step{Use of artificial intelligence}
We used ChatGPT, including Astra 6.3, to develop and check mathematical arguments, formalize the proofs in Lean and prepare the exposition. Claude (Anthropic) assisted with reviewing and improving the exposition and the literature, and suggested Corollary~\ref{cor:inc}. The author takes responsibility for the content.

\begingroup
\small
\pdfbookmark[1]{References}{bibnote}

\endgroup

\begin{thebibliography}{99}
\setlength{\itemsep}{3pt plus 1pt}
\bibitem{Alon}
N. Alon, T.~F. Bloom, W.~T. Gowers, D. Litt, W. Sawin, A. Shankar, J. Tsimerman, V. Wang and M.~M. Wood,
\emph{Remarks on the disproof of the unit distance conjecture},
preprint, 2026, \href{https://arxiv.org/abs/2605.20695}{arXiv:2605.20695}.

\bibitem{CW}
Y. Chen and Y. Wang,
\emph{Constructions and explicit power savings for point--unit-circle incidences},
preprint, 15 November 2026, \href{https://hexagonmath.org/2611.00452v1}{hexagon:2611.00452v1}, Theorem~1.3 and Corollary~1.5.

\bibitem{CS}
K.~L. Clarkson and P.~W. Shor,
\doi{10.1007/BF02187740}{Applications of random sampling in computational geometry, II},
Discrete Comput. Geom. \textbf{4} (1989), 387--421.

\bibitem{Lean}
L. de Moura and S. Ullrich,
\doi{10.1007/978-3-030-79876-5_37}{The Lean 4 theorem prover and programming language},
in \emph{Automated Deduction---CADE 28}, Lecture Notes in Computer Science \textbf{12699}, Springer, 2021, 625--635.

\bibitem{Elekes}
G. Elekes,
\doi{10.1007/BF02579212}{$n$ points in the plane can determine $n^{3/2}$ unit circles},
Combinatorica \textbf{4} (1984), 131.

\bibitem{Erdos}
P. Erd\H{o}s,
\doi{10.1080/00029890.1946.11991674}{On sets of distances of $n$ points},
Amer. Math. Monthly \textbf{53} (1946), 248--250.

\bibitem{E104}
Erd\H{o}s Problems, \href{https://www.erdosproblems.com/104}{\emph{Problem~104}}. See also the
\href{https://erdosproblems.ai/wiki/problems/discrete_geometry/E0104}{list of announced solutions}, updated 22 December 2026.

\bibitem{GK}
L. Guth and N.~H. Katz,
\doi{10.4007/annals.2015.181.1.2}{On the Erd\H{o}s distinct distances problem in the plane},
Ann. of Math. (2) \textbf{181} (2015), 155--190.

\bibitem{KMS}
H. Kaplan, J. Matou\v{s}ek and M. Sharir,
\doi{10.1007/s00454-012-9443-3}{Simple proofs of classical theorems in discrete geometry via the Guth--Katz polynomial partitioning technique},
Discrete Comput. Geom. \textbf{48} (2012), 499--517. See also
\href{https://arxiv.org/abs/1102.5391}{arXiv:1102.5391}, Theorem~2.5.

\bibitem{KT}
N.~H. Katz and G. Tardos,
\doi{10.1090/conm/342/06136}{A new entropy inequality for the Erd\H{o}s distance problem},
in J. Pach (ed.), \emph{Towards a Theory of Geometric Graphs},
Contemp. Math. \textbf{342}, American Mathematical Society, 2004, 119--126.

\bibitem{Mathlib}
The mathlib Community,
\doi{10.1145/3372885.3373824}{The Lean mathematical library},
in \emph{Proceedings of the 9th ACM SIGPLAN International Conference on Certified Programs and Proofs}, ACM, 2020, 367--381.

\bibitem{Milne}
J.~S. Milne, \href{https://www.jmilne.org/math/CourseNotes/ANT.pdf}{\emph{Algebraic Number Theory}},
course notes, version 3.08, 2020, Theorem~7.15.

\bibitem{OAI}
OpenAI, \href{https://github.com/openai/math/tree/main/preprints/A-power-saving-for-planar-unit-distances-September-23-2026}{\emph{A power saving for planar unit distances}}, preprint, 23 September 2026.
\href{https://github.com/openai/math/tree/0364b3e06d1c3b91010358658966a9ae79491f15/lean/OAI/Geometry/UnitDistances}{Accompanying Lean sources}.

\bibitem{OAIlower}
OpenAI, \href{https://cdn.openai.com/pdf/74c24085-19b0-4534-9c90-465b8e29ad73/unit-distance-proof.pdf}{\emph{Planar point sets with many unit distances}}, preprint, 20 May 2026.

\bibitem{PRS}
J. Pach, O.~E. Raz and J. Solymosi,
\doi{10.4230/LIPIcs.SoCG.2026.83}{Erd\H{o}s's unit distance problem and rigidity},
in \emph{42nd International Symposium on Computational Geometry (SoCG 2026)}, LIPIcs \textbf{367}, 2026, 83:1--83:9. See also
\href{https://arxiv.org/abs/2507.15679}{arXiv:2507.15679}, Theorem~8.

\bibitem{Pisier}
G. Pisier,
\href{https://www.numdam.org/item/SAF_1980-1981____A5_0/}{\emph{Remarques sur un résultat non publié de B. Maurey}},
Séminaire d'analyse fonctionnelle, École Polytechnique, 1980--1981, exposé~5, 1--12.

\bibitem{Sawin}
W. Sawin, \emph{An explicit lower bound for the unit distance problem},
preprint, 2026, \href{https://arxiv.org/abs/2605.20579}{arXiv:2605.20579}.

\bibitem{SST}
J. Spencer, E. Szemerédi and W.~T. Trotter, Jr.,
\href{https://trotter.math.gatech.edu/papers/44.pdf}{\emph{Unit distances in the Euclidean plane}},
in B. Bollobás (ed.), \emph{Graph Theory and Combinatorics}, Academic Press, London, 1984, 293--303.

\bibitem{Stacks}
The Stacks Project Authors, \href{https://stacks.math.columbia.edu/tag/00FV}{\emph{The Stacks Project}, Tag 00FV}, Theorem~10.34.1.

\bibitem{StoneTukey}
A.~H. Stone and J.~W. Tukey,
\doi{10.1215/S0012-7094-42-00925-6}{Generalized \textquotedblleft sandwich\textquotedblright\ theorems},
Duke Math. J. \textbf{9} (1942), 356--359.

\bibitem{Szekely}
L.~A. Székely,
\doi{10.1017/S0963548397002976}{Crossing numbers and hard Erd\H{o}s problems in discrete geometry},
Combin. Probab. Comput. \textbf{6} (1997), 353--358.
\end{thebibliography}
\end{document}